\RequirePackage{amsthm}
\documentclass[sn-mathphys-num,pdflatex]{sn-jnl}

\usepackage{amssymb,amsfonts}
\usepackage{mathtools}
\usepackage{needspace}
\usepackage{placeins}
\usepackage{graphicx}
\usepackage{xcolor}
\usepackage{amsopn}
\usepackage{array}
\usepackage{algorithm}

\usepackage{longtable}
\newcolumntype{L}[1]{>{\raggedright\arraybackslash}p{#1}}
\providecommand{\documentpdftitle}{Error Bounds for Diagonal Metric Updates from Secant Information}
\providecommand{\documentpdfsubject}{Composite optimization and diagonal
  metric identification}
\providecommand{\documentpdfkeywords}{diagonal preconditioning,
  secant approximation, metric error bounds, coordinate updates, variable metric methods}
\hypersetup{bookmarksdepth=2,hypertexnames=false,%
pdftitle={\documentpdftitle},pdfauthor={Xinpeng Li and Ya-xiang Yuan},%
pdfsubject={\documentpdfsubject},pdfkeywords={\documentpdfkeywords}}

\makeatletter
\let\sdm@thmstyleone\th@thmstyleone
\def\th@thmstyleone{%
  \sdm@thmstyleone
  \thm@preskip=10pt plus1pt minus1pt\relax
  \thm@postskip=10pt plus1pt minus1pt\relax}
\makeatother
\theoremstyle{thmstyleone}
\newtheorem{theorem}{Theorem}[section]
\newtheorem{proposition}[theorem]{Proposition}
\newtheorem{lemma}[theorem]{Lemma}
\newtheorem{corollary}[theorem]{Corollary}
\newtheorem{assumption}[theorem]{Assumption}

\theoremstyle{thmstylethree}

\theoremstyle{thmstyletwo}

\theoremstyle{thmstyleone}

\makeatletter
\@ifundefined{algorithmic}{%

}{}
\makeatother

\newcommand{\reg}{g}
\newcommand{\artanh}{\operatorname{artanh}}
\newcommand{\prox}{\operatorname{prox}}
\DeclareMathOperator{\diag}{diag}
\newcommand{\clip}{\operatorname{clip}}
\newcommand{\sgn}{\operatorname{sgn}}

\newcommand{\argmin}{\operatorname*{arg\,min}}

\begin{document}

\title[Diagonal Metric Approximation]{Error Bounds for Diagonal Metric Updates from Secant Information}

\author*[1,2]{\fnm{Xinpeng} \sur{Li}}\email{lixinpeng23@mails.ucas.ac.cn}
\author[1]{\fnm{Ya-xiang} \sur{Yuan}}\email{yyx@lsec.cc.ac.cn}

\affil*[1]{\orgdiv{State Key Laboratory of Mathematical Sciences, Academy of
Mathematics and Systems Science}, \orgname{Chinese Academy of Sciences},
\orgaddress{\street{No.~55 Zhongguancun East Road}, \city{Beijing},
\postcode{100190}, \country{China}}}

\affil[2]{\orgname{University of Chinese Academy of Sciences},
\orgaddress{\street{No.~80 Zhongguancun East Road}, \city{Beijing}, \postcode{100190},
\country{China}}}

\abstract{
Diagonal metrics give low-storage proximal steps for composite optimization.
We study when secant-based updates reach a prescribed accuracy and track
a varying diagonal target. Under coordinate coverage and sufficient
error decrease relative to target drift, we establish the sharp tracking
radius and the earliest uniform entry time. Relative displacement and
Hessian row coupling give a criterion for reliable secant ratios.
Clipped ratio and normalized logarithmic secant fitting satisfy the
required decrease on reliable coordinates. Tracking persists with
intermittent unreliable ratios when reliable corrections outweigh error
increases and target drift by a uniform margin in each block.
For positive definite quadratics with a known relative row-coupling
bound below one, we determine the minimax log-metric error attainable
from one secant pair. We derive explicit objective-gap contraction factors
in terms of metric accuracy on quadratics and locally on
quadratic-plus-quartic problems. Controlled experiments support the entry
and tracking bounds. On synthetic and real-data problems, secant-based
calibration can reduce the total number of matrix--vector products even
after accounting for metric acquisition.
}


\maketitle

\section{Introduction}\label{sec:introduction}
Consider the composite optimization problem
\begin{equation}\label{eq:problem}
 \min_{x\in\mathbb R^d} F(x):=f(x)+\reg(x),
\end{equation}
where $f$ is differentiable and $\reg$ is proper, closed and convex.
At iteration $k$, a variable-metric proximal method uses a local quadratic
model of $f$ \cite{CombettesVu2014}:
\begin{equation}\label{eq:proximal-subproblem}
 x_{k+1}=\argmin_{x\in\mathbb R^d}\left\{f(x_k)+\nabla f(x_k)^{\mathsf T}(x-x_k)
 +\frac12(x-x_k)^{\mathsf T}H_k^{-1}(x-x_k)+g(x)\right\}.
\end{equation}
Here $H_k=\diag(h_{i,k})$ is a positive diagonal inverse metric, which
requires only $O(d)$ storage. For a separable regularizer with
inexpensive scalar proximal maps, it allows the subproblem to be solved
coordinatewise. The quality of the model depends on how accurately $H_k$
approximates the inverse diagonal curvature, which we estimate from
secant pairs.

Barzilai--Borwein (BB) methods use secant pairs to choose scalar steps
\cite{Barzilai1988,Raydan1997}.
Weak-secant and least-change updates for general matrices
\cite{DennisWolkowicz1993} lead to diagonal variants such as the
quasi-Cauchy update \cite{ZhuNazarethWolkowicz1999}.
Park et al.~\cite{Park2020} and Yu et al.~\cite{Yu2020}
fit diagonal metrics subject to BB bounds.
SGD-QN uses coordinatewise stochastic secant ratios to adapt individual
learning rates \cite{BordesBottouGallinari2009,BordesEtAl2010}.

In a coupled problem, each coordinate secant ratio includes off-diagonal
terms that can distort the diagonal estimate. Existing analyses address
local Hessian approximation \cite{Andrei2019}, superlinear convergence
for uniformly convex separable objectives \cite{LiWangHuang2022}, and
convergence under controlled metric changes \cite{SuhIsaac2026}.
Tracking bounds for time-varying contractive maps use products of
contraction factors \cite{DallAneseSimonettoBernstein2019}. Secant-based
diagonal updates can leave some coordinates unchanged for several calls.
We therefore ask when such updates reach a prescribed metric accuracy
in finitely many calls and track a varying target.

Our main contributions are as follows.
\begin{enumerate}
\item \textbf{A general finite-entry and tracking theorem.}
If every block of $L$ calls covers all coordinates and the guaranteed
coordinatewise decrease exceeds $L\omega$, the initial excess error and
this margin determine the earliest uniform entry time. From that time
onward, the metric error relative to the current target stays within
the sharp tracking radius $\delta+L\omega$ at every call. Here $\delta$
is the prescribed radius and $\omega$ bounds target drift per call.

\item \textbf{Verifiable conditions and concrete updates.}
We give explicit constants for the coordinatewise error decrease of clipped
ratio and normalized logarithmic secant fitting on reliable coordinates.
For the Park and Yu fits, we show that amplitude and projection obstructions
can persist even with exact secant ratios. When some selected coordinates
are unreliable, a frequency condition specifies how many reliable updates
per block suffice to offset error increases and target drift.

\item \textbf{Metric calibration and contraction.}
For positive definite quadratics, we bound how many calls the two updates
need to attain a prescribed accuracy by reusing a reliable secant pair
with all coordinates selected. Subsequent reliable updates preserve this
accuracy, which controls the spectrum of the scaled Hessian and hence
the objective-gap contraction factor. Under a known relative row-coupling
bound below one, we determine the exact minimax log-metric error from one
secant pair and show that equal-magnitude directions are optimal. For
each such direction, a scaled direct ratio attains the minimax
energy-norm contraction factor for one gradient step.
\end{enumerate}

Section~\ref{sec:interface} proves the entry and tracking theorem.
Section~\ref{sec:classify} analyzes secant reliability and metric updates.
Section~\ref{sec:optimization-applications} gives the optimization guarantees,
and Section~\ref{sec:registered-quadratics} reports the experiments.

\section{Finite-entry and tracking framework}
\label{sec:interface}\label{sec:entrance}
Let $D_k=\diag(D_{i,k})$ be a given positive diagonal target and
$H_k=\diag(h_{i,k})$ the corresponding inverse-metric estimate.
Write $u_{i,k}=\log h_{i,k}$, $u_k=(u_{i,k})_{i=1}^d$ and
$u^*_{i,k}=-\log D_{i,k}$.
At call $k$, let $U_k\subseteq\{1,\ldots,d\}$ be the coordinates selected
for update. For $i\notin U_k$, set $u_{i,k+1}=u_{i,k}$. The coordinate and
maximum errors are
\begin{equation}\label{eq:iface-error}
 t_{i,k}=u_{i,k}-u^*_{i,k},\qquad M_k=\max_i|t_{i,k}|.
\end{equation}
For $\delta\ge0$, $M_k\le\delta$ means that each $h_{i,k}$ is within a
factor $e^\delta$ of $1/D_{i,k}$.
We use the positive part $(a)_+=\max\{a,0\}$ for real $a$.

\begin{assumption}[Coordinate error decrease]
\label{assump:decrease}\label{def:safeguarded}
There exist $\delta\ge0$ and $\mu>0$ such that, at every call $k$,
\begin{equation}\label{eq:retained-decrease}
 |u_{i,k+1}-u^*_{i,k}|
 \le\max\{\delta,\ |u_{i,k}-u^*_{i,k}|-\mu\},
 \qquad i\in U_k.
\end{equation}
\end{assumption}

\begin{assumption}[$L$-covering]\label{assump:covering}
There is an integer $L\ge1$ such that every coordinate lies in $U_k$ for at
least one $k$ in every block of $L$ consecutive calls. 
\end{assumption}

\begin{assumption}[Bounded target variation]\label{assump:drift}
There exists a constant $\omega\ge0$ such that
\begin{equation}\label{eq:drift-bound}
 |u^*_{i,k+1}-u^*_{i,k}|\le\omega\qquad\hbox{for every $i$ and $k$.}
\end{equation}
\end{assumption}

\begin{theorem}[Finite-step error bounds]\label{thm:entrance}
Suppose Assumptions~\ref{assump:decrease}, \ref{assump:covering}
and~\ref{assump:drift} hold with $\delta$, $\mu$, $L$ and
$\omega$. The following statements hold:
\begin{enumerate}
\item For every $k$,
 \begin{equation}\label{eq:block}
  M_{k+L}\le\max\{\delta,\ M_k-\mu\}+L\omega;
 \end{equation}
\item If $L\omega<\mu$, then
 \begin{equation}\label{eq:tracking}
  M_k\le\delta+L\omega\qquad\text{for every } k\ge N_*,
 \end{equation}
 where
 \begin{equation}\label{eq:count}
  N_*:=L\left\lceil\frac{(M_0-\delta-\omega)_+}{\mu-L\omega}\right\rceil.
 \end{equation}
 For fixed $M_0$, the tracking radius $\delta+L\omega$ is sharp, and $N_*$
 is the earliest uniform entry time for this radius.
\end{enumerate}
\end{theorem}

\begin{proof}
For $i\in U_k$, Assumption~\ref{assump:decrease} bounds
$|u_{i,k+1}-u^*_{i,k}|$ by $\max\{\delta,|t_{i,k}|-\mu\}$. For
$i\notin U_k$, this error equals $|t_{i,k}|$ because $u_{i,k+1}=u_{i,k}$.
The triangle inequality and Assumption~\ref{assump:drift} then give, for
every coordinate,
\[
 |t_{i,k+1}|\le |u_{i,k+1}-u^*_{i,k}|+\omega
 \le\max\{\delta,|t_{i,k}|\}+\omega.
\]
Let $k+a$ be the first call in the block that selects $i$, where
$0\le a<L$. Until then only the target changes, so
$|t_{i,k+a}|\le M_k+a\omega$. Applying the decrease at call $k+a$ and
the preceding bound at the remaining calls gives
\[
 |t_{i,k+L}|\le
 \max\{\delta,M_k+a\omega-\mu\}+(L-a)\omega
 \le\max\{\delta,M_k-\mu\}+L\omega,
\]
which proves \eqref{eq:block}.
Suppose $L\omega<\mu$ and write $k=jL+r$ with $0\le r<L$.
The one-call bound gives $M_r\le\max\{M_0,\delta\}+r\omega$.
Iterating \eqref{eq:block} from call $r$ yields
\[
 M_k\le\max\{\delta+L\omega,M_r-j(\mu-L\omega)\}.
\]
For $k\ge N_*$, we have $j(\mu-L\omega)\ge(M_0-\delta-\omega)_+$,
so the second term is at most $\delta+(r+1)\omega\le\delta+L\omega$.

For sharpness, take one coordinate with $u_0=M_0$ and $u_k^*=-k\omega$.
At calls $k=L-1,2L-1,\ldots$, set $u_{k+1}=u_k^*+\max\{\delta,M_k-\mu\}$
and hold $u$ fixed between updates. This satisfies all three assumptions.
For $k=jL+L-1$, the target has drifted by $k\omega$ and each of the $j$
updates changes the current-target error by at least $-\mu$. Thus
\[
 M_{jL+L-1}\ge M_0-j(\mu-L\omega)+(L-1)\omega.
\]
If $N_*>0$, the right-hand side exceeds $\delta+L\omega$ for
$j=N_*/L-1$, proving minimality. For $j\ge1$, the
last update leaves error at least $\delta$ relative to its target and
$L$ calls of drift give $M_{jL+L-1}\ge\delta+L\omega$.
\end{proof}

We next examine when secant-based updates satisfy Assumption~\ref{assump:decrease}.

\section{Secant pairs and metric updates}\label{sec:classify}
\subsection{Reliable coordinates and Hessian bounds}\label{sec:observation-structural}
Assume that $f$ is twice continuously differentiable on a region containing
each secant segment. For $s_k=x_{k+1}-x_k$ and
$y_k=\nabla f(x_{k+1})-\nabla f(x_k)$, the integral Taylor formula gives
\begin{equation}\label{eq:path-hessian}
 y_k=\bar G_ks_k,\qquad
 \bar G_k=\int_0^1\nabla^2 f(x_k+\tau s_k)\,d\tau .
\end{equation}

For the secant pair $(s_k,y_k)$, take $D_{i,k}=(\bar G_k)_{ii}>0$ as the
target diagonal curvature in Section~\ref{sec:interface}.
Write $s_{i,k}$ and $y_{i,k}$ for the $i$th components of $s_k$ and $y_k$,
respectively. For $s_{i,k}\ne0$, the relative error in using $y_{i,k}/s_{i,k}$
to estimate this curvature is
\begin{equation}\label{eq:cross-observation}
 \varepsilon_{i,k}=\frac{y_{i,k}}{(\bar G_k)_{ii}s_{i,k}}-1
 =\frac{\sum_{j\ne i}(\bar G_k)_{ij}s_{j,k}}{(\bar G_k)_{ii}s_{i,k}}.
\end{equation}

A smaller $|\varepsilon_{i,k}|$ means that $y_{i,k}/s_{i,k}$ estimates
$D_{i,k}$ more accurately. The updates below select only coordinates with
finite components and $s_{i,k}y_{i,k}>0$. For $0\le\zeta<1$, define the set of
$\zeta$-reliable update coordinates by
\begin{equation}\label{eq:reliable-set}
 O_k=\{i\in U_k:\ |\varepsilon_{i,k}|\le\zeta\}.
\end{equation}
If $f$ is coordinatewise separable, then $\bar G_k$ is diagonal and $O_k=U_k$
with $\zeta=0$. For coupled $f$, we bound the error in
\eqref{eq:cross-observation} using row coupling and relative displacement.

The relative row coupling of the path-averaged Hessian is
\begin{equation}\label{eq:offdiag-weight}
 R_{i,k}=\frac{\sum_{j\ne i}|(\bar G_k)_{ij}|}{(\bar G_k)_{ii}}.
\end{equation}
For $\eta\in[0,1]$, the relative-displacement screen
retains the set
\begin{equation}\label{eq:relative-displacement-set}
 \mathcal R_k(\eta)=\{i:|s_{i,k}|\ge\eta\max_j|s_{j,k}|\}.
\end{equation}
Taking $\eta=0$ imposes no relative restriction.
\begin{proposition}[Reliability under relative displacement screening]\label{prop:offline-suff}
Let $s_k\ne0$ and $0<\eta\le1$. If $\max_iR_{i,k}\le\eta\zeta$, then
$|\varepsilon_{i,k}|\le\zeta$ for every $i\in\mathcal R_k(\eta)$.
\end{proposition}

\begin{proof}
By \eqref{eq:cross-observation} and the triangle inequality,
$|\varepsilon_{i,k}|\le R_{i,k}\|s_k\|_\infty/|s_{i,k}|$.
For $i\in\mathcal R_k(\eta)$, we have $|s_{i,k}|\ge\eta\|s_k\|_\infty>0$, so
$|\varepsilon_{i,k}|\le R_{i,k}/\eta\le\zeta$.
\end{proof}

To choose $\eta$ using Hessian information, define the regional upper bound
\begin{equation}\label{eq:offdiag-structural}
 R_{i,k}\le\bar R_i:=
 \frac{\sup_x\sum_{j\ne i}|\partial^2_{ij}f(x)|}
 {\inf_x\partial^2_{ii}f(x)},
\end{equation}
where the supremum and infimum are taken over a region containing the
secant segments and the denominator is positive.
A bound on $\max_i\bar R_i$ thus guides the choice of $\eta$.

For $i\in U_k$, define the log secant error by
\[
 q_{i,k}=\log\frac{s_{i,k}}{y_{i,k}}-u^*_{i,k}.
\]
Equation~\eqref{eq:cross-observation} gives
$q_{i,k}=-\log(1+\varepsilon_{i,k})$. Since
$\log(1+\zeta)\le-\log(1-\zeta)$, the bound
$|\varepsilon_{i,k}|\le\zeta$ gives
\begin{equation}\label{eq:ratio-onestep}
 |q_{i,k}|\le\beta(\zeta),\qquad i\in O_k,
\end{equation}
where $\beta(\zeta)=-\log(1-\zeta)$.

\subsection{The clipped ratio update}\label{sec:ratio}
For $\epsilon_{\rm norm}>0$, we define the set of selected coordinates by
\begin{equation}\label{eq:ratio-screen}
 U_k=\{i\in\mathcal R_k(\eta): s_{i,k}y_{i,k}>0,\quad
 |s_{i,k}|+|y_{i,k}|>\epsilon_{\rm norm}\}.
\end{equation}
We suppress the call index in the coordinate formulas below.
The direct ratio rule is
\begin{equation}\label{eq:ratio-map}
 u_i^+=\log(s_i/y_i),\qquad i\in U_k.
\end{equation}
With $L$-covering and $O_k=U_k$, the last update of each coordinate is at
most $L$ calls old for $k\ge L$. By \eqref{eq:ratio-onestep} and the drift
bound, $M_k\le\beta(\zeta)+L\omega$ for all $k\ge L$.
An unreliable selected ratio can make the log error arbitrarily large in
one call. For a clipping threshold $\kappa_{\log}>0$, we propose the
clipped ratio update given by
\begin{equation}\label{eq:clipped-ratio-update}
 u_i^+=u_i+\clip\left(\log(s_i/y_i)-u_i,-\kappa_{\log},\kappa_{\log}\right),
 \qquad i\in U_k.
\end{equation}
Here $\clip(z,l,h)=\min\{h,\max\{l,z\}\}$.

\begin{proposition}[Coordinate error bound for the clipped ratio update]
\label{prop:clipped-ratio-coordinate}
For the update \eqref{eq:clipped-ratio-update}, let $t_i=u_i-u_i^*$ and
$t_i^+=u_i^+-u_i^*$. Each coordinate in $O_k$ satisfies
\begin{equation}\label{eq:ratio-recursion}
 |t_i^+|\le\max\{\beta(\zeta),|t_i|-\kappa_{\log}\}.
\end{equation}
\end{proposition}
\begin{proof}
For $i\in O_k$, \eqref{eq:ratio-onestep} gives $|q_i|\le\beta(\zeta)$ and
\eqref{eq:clipped-ratio-update} gives
$t_i^+=t_i+\clip(q_i-t_i,-\kappa_{\log},\kappa_{\log})$.
Hence $t_i^+$ lies between $t_i$ and $q_i$.
If $|t_i^+|>\beta(\zeta)$, then $t_i^+\ne q_i$ and $t_i^+$ has the sign of $t_i$.
The step has length $\kappa_{\log}$ toward $q_i$, so
$|t_i^+|=|t_i|-\kappa_{\log}$.
Together with the case $|t_i^+|\le\beta(\zeta)$, this proves
\eqref{eq:ratio-recursion}.
\end{proof}

\begin{corollary}[Error decrease for the clipped ratio update]\label{cor:ratio-safeguarded}
Suppose $O_k=U_k$ at every call.
If $0<\underline\kappa\le\kappa_{\log}$ at every call, the clipped rule
satisfies Assumption~\ref{assump:decrease} with
$\delta=\beta(\zeta)$ and $\mu=\underline\kappa$.
Under $L$-covering and target drift bounded by $\omega$,
Theorem~\ref{thm:entrance} gives finite entry and tracking when
$L\omega<\underline\kappa$.
\end{corollary}

If every selected secant ratio is exact, take $\zeta=0$ and hence
$\delta=\beta(0)=0$.
\subsection{Amplitude and projection obstructions}\label{sec:parkyu}
Park et al.\ fit a diagonal Hessian approximation \cite{Park2020}.
The SRG-DBB method of Yu et al.\ fits a diagonal inverse metric
\cite{Yu2020}. The respective coordinate fits are
\begin{align}
 d_i^+&=\frac{d_i^{\rm old}+\beta_{\rm P}s_iy_i}{1+\beta_{\rm P}s_i^2},\\
 h_i^+&=\frac{h_i^{\rm old}+\beta_{\rm Y}s_iy_i}{1+\beta_{\rm Y}y_i^2}.
\end{align}
\Needspace{4\baselineskip}
Here $d_i$ denotes a Hessian-side diagonal, and $\beta_{\rm P},\beta_{\rm Y}>0$
are reciprocals of the proximal fit weights. We analyze projections based
on the standard inverse-metric BB endpoints $\mathrm{BB1}=\|s\|_2^2/(s^Ty)$
and $\mathrm{BB2}=(s^Ty)/\|y\|_2^2$. Park projects $d_i^+$ onto
$[1/\mathrm{BB1},1/\mathrm{BB2}]$ before taking its reciprocal. Yu projects
$h_i^+$ onto the interval obtained by scaling both endpoints of
$[\mathrm{BB2},\mathrm{BB1}]$ by a common positive factor.

For fixed fitting weights, small-amplitude secants can produce arbitrarily
small metric updates. Moreover, projection onto the BB interval can prevent
recovery of target entries outside that interval.
\begin{proposition}[Amplitude dependence and BB projection]
\label{prop:parkyu-fail}
For exact secants $y=Ds$ with $s\ne0$ and positive diagonal $D=\diag(D_i)$,
the coordinate fits above have the following properties.
\begin{enumerate}
\item Fix a coordinate and suppress its index. Write $(s,y)=\tau(\bar s,\bar y)$
with $\tau>0$, $\bar s\bar y>0$ and $\bar s^2+\bar y^2=1$.
Let $h^{\rm old}$ be the current inverse-metric entry and
$h^*=\bar s/\bar y$ its target. Define $t=\log(h^{\rm old}/h^*)$ and
$t^+=\log(h^+/h^*)$, using $h^{\rm old}=1/d^{\rm old}$ and $h^+=1/d^+$
for Park. The unprojected log errors $t^{{\rm Yu},+}$ and $t^{{\rm P},+}$
satisfy
\begin{align}
 e^{t^{{\rm Yu},+}}-1&=\frac{e^t-1}{1+\beta_{\rm Y}\tau^2\bar y^2}.\label{eq:parkyu-identity}\\
 e^{-t^{{\rm P},+}}-1&=\frac{e^{-t}-1}{1+\beta_{\rm P}\tau^2\bar s^2}.
\end{align}
With fixed positive weights, normalized direction and nonzero $t$,
the error decrease is $O(\tau^2)$ as $\tau\downarrow0$.
Thus a uniform positive decrement requires control of amplitude or
amplitude-dependent weights.
\item If $\kappa=\max_iD_i/\min_iD_i>1$, then the BB inverse-metric
interval has log-width at most
$\log((\kappa+1)^2/(4\kappa))<\log\kappa$.
For every such $D$, there is a target inverse-metric entry $1/D_i$
outside the BB interval with log-distance at least
\begin{equation}\label{eq:pin-floor}
 \log\frac{2\kappa}{\kappa+1}.
\end{equation}
If such a coordinate is selected and starts at the nearest endpoint,
the projected update violates
Assumption~\ref{assump:decrease}
for every radius below this value.
\end{enumerate}
\end{proposition}
\begin{proof}
Use $sy=h^*y^2$ in the Yu fit and $sy=s^2/h^*$ in the Park fit.
Subtracting the target from each fit and dividing by it gives the two identities.
For Yu, set $\theta=(1+\beta_{\rm Y}\tau^2\bar y^2)^{-1}$. By
\eqref{eq:parkyu-identity}, $t^+-t=\log(1+(\theta-1)(1-e^{-t}))=O(\tau^2)$
for fixed $t$. The Park identity gives the same estimate with $-t$ and
$-t^+$ in place of $t$ and $t^+$. When $|t|>\delta$, sufficiently small
$\tau$ keeps $|t^+|>\delta$ and makes $|t|-|t^+|$ smaller than any prescribed
$\mu>0$.

For the projection bound, set $a=\min_i D_i$, $b=\max_i D_i$ and
$x=\sum_i D_is_i^2/\|s\|_2^2$. Summing $(D_i-a)(b-D_i)s_i^2\ge0$ gives
$\sum_i D_i^2s_i^2\le((a+b)x-ab)\|s\|_2^2$. Thus the ratio of the
upper to the lower BB endpoint satisfies
\[
 \frac{\|s\|_2^2\|y\|_2^2}{(s^Ty)^2}
 \le \frac{(a+b)x-ab}{x^2}
 \le \frac{(a+b)^2}{4ab}=\frac{(\kappa+1)^2}{4\kappa}<\kappa.
\]
Maximizing at $x=2ab/(a+b)$ gives the Kantorovich bound
\cite[eq.~(1)]{Newman1960}.
The ratio is unchanged by a common positive scaling of the endpoints.

Enlarging the BB log interval of width $w$ to include both extreme log
targets requires a total extension of at least $\log\kappa-w$.
At least one of the two distances is therefore at least
$(\log\kappa-w)/2$, which gives \eqref{eq:pin-floor}. Start that coordinate at the
endpoint nearest to its target. Each fitted inverse-metric entry lies
between the old entry and the target, so projection returns the same
endpoint. To realize this obstruction on a selected coordinate, take
$s=\tau\mathbf{1}$ and $y=Ds$. Every coordinate has positive secant
curvature and maximal relative displacement. A common increase in $\tau$
passes any fixed lower amplitude threshold without changing the BB interval.
The selected extreme coordinate then retains its error for every $\delta$
below \eqref{eq:pin-floor}.
\end{proof}

\subsection{Normalized logarithmic secant fitting}\label{sec:lpb}
To address the amplitude and BB projection obstructions in
Section~\ref{sec:parkyu}, we propose normalized logarithmic secant
fitting (NLSF). On each selected coordinate, NLSF normalizes the secant
residual to make the correction invariant under common positive
rescaling of the pair. It sets the new log-metric entry directly by
taking a gradient step on the resulting loss.

Define the symmetric residual $r_i(v)=e^{-v/2}s_i-e^{v/2}y_i$,
where $v=\log h_i$ is the trial log coordinate.
To normalize $r_i(v)$, define its amplitude as the sum of the magnitudes
of its two terms
\begin{equation}\label{eq:residual}
 a_i(v)=e^{-v/2}|s_i|+e^{v/2}|y_i|.
\end{equation}
A common positive rescaling of $s_i$ and $y_i$ multiplies $r_i(v)$ and
$a_i(v)$ by the same factor, leaving their ratio unchanged.
For $s_iy_i>0$, the residual vanishes at the log of the reciprocal
secant ratio $\widehat u_i=\log|s_i|-\log|y_i|$.
In this case, $a_i(v)^2-r_i(v)^2=4|s_iy_i|$, so $|r_i(v)/a_i(v)|<1$.

We use twice the scalar S-divergence~\cite{Sra2016} as the logarithmic
fitting loss:
\[
 \phi_i(v)=2\delta_S^2(e^v,e^{\widehat u_i})
          =-\log\!\left(1-\left(\frac{r_i(v)}{a_i(v)}\right)^2\right)
          =2\log\cosh\!\left(\frac{v-\widehat u_i}{2}\right).
\]
The loss is minimized at $v=\widehat u_i$. Its derivative is the
signed normalized residual
\[
 \phi_i'(v)=-\sgn(s_i)\frac{r_i(v)}{a_i(v)}
          =\tanh\!\left(\frac{v-\widehat u_i}{2}\right).
\]
At call $k$, set $a_{i,k}=a_i(u_{i,k})$ for the current pair and write
$\widehat u_{i,k}$ for its log secant ratio. NLSF selects
\begin{equation}\label{eq:nlsf-screen}
 U_k=\{i\in\mathcal R_k(\eta): s_{i,k}y_{i,k}>0,\quad
 a_{i,k}>\epsilon_{\rm norm}\}.
\end{equation}
\Needspace{11\baselineskip}
For $0<\lambda_0\le\lambda_k\le2$, take one gradient step on $\phi_i$
for each $i\in U_k$ by minimizing the linearized loss with a quadratic
penalty on the change in the log metric:
\[
 \min_{v\in\mathbb R}\left\{\phi_i'(u_{i,k})(v-u_{i,k})
                       +\frac{(v-u_{i,k})^2}{2\lambda_k}\right\}.
\]
Setting the derivative of this model to zero gives
$v=u_{i,k}-\lambda_k\phi_i'(u_{i,k})$. Hence NLSF returns
\begin{equation}\label{eq:nlsf-return}
 u_{i,k+1}=\begin{cases}
 u_{i,k}-\lambda_k
 \tanh\!\left(\dfrac{u_{i,k}-\widehat u_{i,k}}{2}\right),
 &i\in U_k,\\
 u_{i,k},&i\notin U_k.
 \end{cases}
\end{equation}

\Needspace{9\baselineskip}
\begin{proposition}[Optimal uniform error decrease for NLSF]\label{prop:nlsf-safeguarded}
Fix $\delta>\beta(\zeta)$ and $0<\lambda_0\le2$.
For a selected coordinate, let $t$ and $t^+$ be its errors before and after
\eqref{eq:nlsf-return}, measured against the same target. Let $\varepsilon$
be its relative secant error and $\lambda$ the NLSF step size. The largest
uniform decrement in \eqref{eq:retained-decrease} is
\[
 \mu_\delta^\zeta
 =\inf_{\substack{t\in\mathbb R,\ |\varepsilon|\le\zeta,\ \lambda\in[\lambda_0,2]\\
                   |t^+|>\delta}}\bigl(|t|-|t^+|\bigr).
\]
It is the unique solution in $(0,\lambda_0)$ of
\begin{equation}\label{eq:nlsf-mu-main}
 \mu_\delta^\zeta=\lambda_0
 \tanh\!\left(\frac{\delta-\beta(\zeta)+\mu_\delta^\zeta}{2}\right).
\end{equation}
In particular, $\mu_\delta^\zeta\ge\lambda_0\tanh((\delta-\beta(\zeta))/2)$.
\end{proposition}

\begin{proof}
If $|t^+|\le\delta$, \eqref{eq:retained-decrease} holds for any decrement.
Otherwise it requires $\mu\le |t|-|t^+|$, which gives the infimum in the
statement.
Since $\lambda_0\le2$ and $\delta>\beta(\zeta)$, the right-hand side of
\eqref{eq:nlsf-mu-main} minus its left-hand side decreases strictly from
positive to negative on $[0,\lambda_0]$.
Let $q=-\log(1+\varepsilon)$ be the log secant error. By
\eqref{eq:ratio-onestep}, $|q|\le\beta(\zeta)$, and \eqref{eq:nlsf-return}
gives $t^+=t-\lambda\tanh((t-q)/2)$.
Since $|\tanh(v/2)|\le|v|/2$ and $\lambda\le2$, $t^+$ lies between
$t$ and $q$. Since $|q|<\delta$, the remaining case $|t^+|>\delta$
requires $|t|>\delta$ with $t$ and $t^+$ of the same sign.
Taking absolute values in the update then gives
\[
 |t^+|\le G(|t|),\qquad G(a)=a-\lambda_0\tanh((a-\beta(\zeta))/2).
\]
Since $G$ is strictly increasing on $[\delta,\infty)$ and
$G(\delta+\mu_\delta^\zeta)=\delta$, we have $|t|>\delta+\mu_\delta^\zeta$.
It follows that $|t|-|t^+|\ge |t|-G(|t|)\ge\mu_\delta^\zeta$.
To see sharpness, take $q=\beta(\zeta)$ and $\lambda=\lambda_0$. As $t$
decreases to $\delta+\mu_\delta^\zeta$ from above, $t^+=G(t)>\delta$ and
the decrement tends to $\mu_\delta^\zeta$.
The ratio with $q=\beta(\zeta)$ occurs for a two-dimensional Hessian
with diagonal entries one, off-diagonal entries $-\zeta$ and a sufficiently
large equal positive displacement in both coordinates.
\end{proof}

If $O_k=U_k$ at every call, Theorem~\ref{thm:entrance} applies under
$L$-covering and target drift $\omega$ with $L\omega<\mu_\delta^\zeta$.

\subsection{Tracking with partially reliable secants}
\label{sec:intermittent}\label{sec:unreliable-updates}
An update using an unreliable ratio can increase the error. Fix
$\delta\ge0$. Using the current target $u^*_{i,k}$, define the excess
above $\delta$ before and after the update by
\[
 E_{i,k}=(|t_{i,k}|-\delta)_+,\qquad
 E_{i,k}^+=(|u_{i,k+1}-u^*_{i,k}|-\delta)_+.
\]

\begin{proposition}[One-step error bounds for clipped ratio and NLSF]\label{prop:unreliable-influence}
For clipped ratio with fixed $0<\kappa_{\log}<\infty$, take
$\delta\ge\beta(\zeta)$ and $\mu=\kappa_{\log}$.
For NLSF with $\lambda_k=\lambda\in(0,2]$, take $\delta>\beta(\zeta)$ and
$\mu=\mu_\delta^\zeta$ from \eqref{eq:nlsf-mu-main} with $\lambda_0=\lambda$.
For each $i\in U_k\setminus O_k$, let $Q_{i,k}\ge |q_{i,k}|$ and define
\begin{equation}\label{eq:intermittent-influence}
 b_{i,k}=
 \begin{cases}
 \min\{\kappa_{\log},(Q_{i,k}-\delta)_+\},&\text{clipped ratio},\\
 \lambda\tanh((Q_{i,k}-\delta)_+/2),&\text{NLSF}.
 \end{cases}
\end{equation}
Set $b_{i,k}=0$ for $i\in O_k$ or $i\notin U_k$.
Taking $Q_{i,k}=\infty$ gives uniform bounds
$b_{\max}=\kappa_{\log}$ for clipped ratio and $b_{\max}=\lambda$ for NLSF.
For either update, the one-step error satisfies
\begin{equation}\label{eq:intermittent-one-step}
 E_{i,k}^+\le
 \begin{cases}
 (E_{i,k}-\mu)_+,&i\in O_k,\\
 E_{i,k}+b_{i,k},&i\in U_k\setminus O_k,\\
 E_{i,k},&i\notin U_k.
 \end{cases}
\end{equation}
\end{proposition}

\begin{proof}
The reliable-coordinate bound follows from
Propositions~\ref{prop:clipped-ratio-coordinate} and~\ref{prop:nlsf-safeguarded}.
For $i\in U_k\setminus O_k$, suppress the indices and define
\[
 \psi(z)=\begin{cases}
 \clip(z,-\kappa_{\log},\kappa_{\log}),&\text{clipped ratio},\\
 \lambda\tanh(z/2),&\text{NLSF}.
 \end{cases}
\]
The updated error is $F_q(t)=t+\psi(q-t)$.
For clipped ratio, $F_q$ has slopes zero or one. For NLSF,
\[
 F_q'(t)=1-\frac{\lambda}{2}\operatorname{sech}^2((q-t)/2)\in[0,1],
\]
since $0<\lambda\le2$. Thus both maps are nondecreasing and 1-Lipschitz.
Since $F_q$ is nondecreasing, the largest excess on $[-\delta,\delta]$
is the larger of $(F_q(\delta)-\delta)_+$ and $(-F_q(-\delta)-\delta)_+$.
Substituting $F_q$ and using oddness and monotonicity of $\psi$ gives
\[
 b=\max\{[\psi(q-\delta)]_+,[\psi(-q-\delta)]_+\}
   =\psi((|q|-\delta)_+).
\]
This is \eqref{eq:intermittent-influence} with $Q=|q|$; replacing $|q|$
by an upper bound $Q$ can only increase it.
For any $t$, let $c=\clip(t,-\delta,\delta)$. The Lipschitz bound gives
\[
 (|F_q(t)|-\delta)_+
 \le |F_q(t)-F_q(c)|+(|F_q(c)|-\delta)_+
 \le (|t|-\delta)_++b.
\]
Combining these bounds with the update convention in
Section~\ref{sec:interface} proves \eqref{eq:intermittent-one-step}.
When $|q|>\delta$, the choice $t=\sgn(q)\delta$ attains the bound with $Q=|q|$.
\end{proof}

The one-step bounds and target variation together give the following
entry and tracking guarantee.

\begin{theorem}[Entry and tracking with partially reliable secants]
\label{thm:intermittent}
Let $L\ge1$ be an integer and consider a finite or infinite sequence of
at least $L$ calls satisfying \eqref{eq:intermittent-one-step}. Fix a nonempty
$\mathcal J\subseteq\{1,\ldots,d\}$. For each $i\in\mathcal J$, assume that
$|u^*_{i,k+1}-u^*_{i,k}|\le\nu_{i,k}$ at every call and that constants
$C_i\ge0$ and $\Gamma_i>0$ satisfy
\begin{equation}\label{eq:intermittent-blocks}
\begin{aligned}
 \sum_{k=j}^{j+L-1}(b_{i,k}+\nu_{i,k})&\le C_i,\\
 \mu\sum_{k=j}^{j+L-1}{\bf1}_{\{i\in O_k\}}
 -\sum_{k=j}^{j+L-1}(b_{i,k}+\nu_{i,k})&\ge\Gamma_i
\end{aligned}
\end{equation}
on every block of $L$ consecutive calls in the sequence, where $j$ is the
first call of the block.
Then
\begin{equation}\label{eq:intermittent-entry}
 E_{i,n}\le C_i+(E_{i,0}-\lfloor n/L\rfloor\Gamma_i)_+
\end{equation}
for each $i\in\mathcal J$ and every integer $n\ge0$ for which the sequence
contains at least $n$ calls. For such $n$, if
$n\ge N_i:=L\lceil E_{i,0}/\Gamma_i\rceil$, then $|t_{i,n}|\le\delta+C_i$.
\end{theorem}

\begin{proof}
For each $i\in\mathcal J$, suppress its index and put
$r_k=b_{i,k}+\nu_{i,k}$ and $a_k=\mu{\bf1}_{\{i\in O_k\}}$.
Adding target variation to \eqref{eq:intermittent-one-step} gives
\[
 E_{k+1}\le(E_k-a_k)_++r_k=\max\{r_k,E_k+r_k-a_k\}.
\]
Expanding this recurrence for $n\ge1$ gives
\begin{equation}\label{eq:intermittent-expansion}
 E_n\le\max\left\{E_0+\sum_{k=0}^{n-1}(r_k-a_k),\,
 \max_{0\le j<n}\left[r_j+\sum_{k=j+1}^{n-1}(r_k-a_k)\right]\right\}.
\end{equation}
By \eqref{eq:intermittent-blocks}, each length-$L$ block satisfies
$\sum(r_k-a_k)\le-\Gamma_i$.
Every interval of fewer than $L$ consecutive calls is contained in a
block of $L$ consecutive calls in the sequence. Since $r_k\ge0$,
\eqref{eq:intermittent-blocks} bounds the sum of $r_k$ over that interval by $C_i$.
Splitting the first sum in \eqref{eq:intermittent-expansion} into
$\lfloor n/L\rfloor$ full blocks and a remainder gives the bound
$E_0-\lfloor n/L\rfloor\Gamma_i+C_i$.

For $0\le j<n$, write $n-j=p+qL$ with integers $1\le p\le L$ and
$q\ge0$. Then
\[
 r_j+\sum_{k=j+1}^{n-1}(r_k-a_k)
 \le\sum_{k=j}^{j+p-1}r_k-q\Gamma_i
 \le C_i.
\]
Both terms are therefore bounded by
$C_i+(E_0-\lfloor n/L\rfloor\Gamma_i)_+$, which proves
\eqref{eq:intermittent-entry}. At $n=0$ the bound is immediate.
For $n\ge N_i$, the positive-part term vanishes and $E_n\le C_i$.
\end{proof}

\begin{corollary}[A frequency condition]\label{cor:intermittent-frequency}
Consider a sequence of at least $L$ calls satisfying
\eqref{eq:intermittent-one-step}.
For each coordinate, suppose every length-$L$ block contains
at least $m$ reliable updates and at most $h$ unreliable updates.
Assume its target has total variation at most $V$ over each block and
$b_{i,k}\le b_{\max}$ on every unreliable update.
If
\[
 \Gamma=m\mu-hb_{\max}-V>0,
\]
then Theorem~\ref{thm:intermittent} holds with $C_i=C=hb_{\max}+V$ and
$\Gamma_i=\Gamma$.
\end{corollary}

\begin{proof}
Substitute $\nu_{i,k}=|u^*_{i,k+1}-u^*_{i,k}|$ and the count bounds
into \eqref{eq:intermittent-blocks} to obtain the stated constants.
\end{proof}

With a fixed target and the bounds $b_{\max}$ above, Corollary~\ref{cor:intermittent-frequency}
requires $m>h$ for clipped ratio.
For NLSF, the explicit lower bound on $\mu_\delta^\zeta$ gives
$\delta>\beta(\zeta)+2\artanh(h/m)$ as a sufficient condition when $m>h$.

\section{Convergence with secant-based diagonal metrics}
\label{sec:optimization-applications}
Throughout this section, $F=f+g$ is the objective in \eqref{eq:problem},
$g$ is proper, closed and convex, and $x^*$ denotes the minimizer of $F$.
For $P\succ0$, write $\|v\|_P=(v^TPv)^{1/2}$ and define
$\prox_\psi^P(v)=\argmin_z\{\psi(z)+\|z-v\|_P^2/2\}$.

Starting from $x_0\in\operatorname{dom}g$, replace $H_k$ in
\eqref{eq:proximal-subproblem} by $\alpha_k H_k$ for $\alpha_k>0$ to obtain
\begin{equation}\label{eq:metric-proximal-iteration}
\begin{aligned}
 x_{k+1}&=\argmin_{x\in\mathbb R^d}\left\{\nabla f(x_k)^T(x-x_k)
 +\frac{1}{2\alpha_k}\|x-x_k\|_{H_k^{-1}}^2+g(x)\right\}\\
 &=\prox_{\alpha_k g}^{H_k^{-1}}(x_k-\alpha_k H_k\nabla f(x_k)).
\end{aligned}
\end{equation}
The resulting secant pair $s_k=x_{k+1}-x_k$ and
$y_k=\nabla f(x_{k+1})-\nabla f(x_k)$ is used in clipped ratio or NLSF
to obtain $H_{k+1}$.

\Needspace{7\baselineskip}
\subsection{Convergence under strong convexity}
Taylor et al.\ \cite[Theorem~3.3]{TaylorHendrickxGlineur2018} established
a sharp one-step objective-gap contraction bound for Euclidean proximal
gradient under global strong convexity and smoothness.
Li and Yuan \cite[Lemma~4.5]{LiYuanDBS2026} obtained a contraction bound for
variable-metric steps using separate curvature and metric bounds.
For convex $f\in C^2(\mathbb R^d)$, we extend these results to a proximal
gradient step restricted to a closed convex set $C$, obtaining the squared
contraction factor with metric-scaled Hessian bounds only on $C$.

\begin{lemma}[One-step contraction of the objective gap]\label{lem:local-one-step-rate}
Let $f\in C^2(\mathbb R^d)$ be convex and $H\succ0$.
For a closed convex set $C$ intersecting $\operatorname{dom}g$,
define $F_C=F+\delta_C$,
$g_C=g+\delta_C$ and $F_C^*=\inf F_C$, where $\delta_C$ is zero on $C$
and $+\infty$ outside. Suppose
\[
 \ell H^{-1}\preceq\nabla^2 f(z)\preceq uH^{-1}
 \qquad(z\in C),\qquad 0<\ell\le u.
\]
For $x\in\operatorname{dom}F_C$ and $0<\alpha<2/u$, set
$x^+=\prox_{\alpha g_C}^{H^{-1}}(x-\alpha H\nabla f(x))$. Then
\begin{equation}\label{eq:local-one-step-rate}
 F_C(x^+)-F_C^*\le
 \max\{|1-\alpha\ell|,|1-\alpha u|\}^2\bigl(F_C(x)-F_C^*\bigr).
\end{equation}
\end{lemma}

\begin{proof}
Put $\rho=\max\{|1-\alpha\ell|,|1-\alpha u|\}$.
The lower Hessian bound makes the proper closed function $F_C$
$\ell$-strongly convex in the $H^{-1}$-norm, so its minimum is attained.
For $x,y\in\operatorname{dom}F_C$, Taylor's formula gives
$\nabla f(x)-\nabla f(y)=\bar G(x-y)$, where the average Hessian
$\bar G$ along $[x,y]$ satisfies $\ell I\preceq H^{1/2}\bar G H^{1/2}\preceq uI$.
The bound $\|I-\alpha H^{1/2}\bar G H^{1/2}\|_2\le\rho$ gives
\[
 \|(x-y)-\alpha H(\nabla f(x)-\nabla f(y))\|_{H^{-1}}
 \le\rho\|x-y\|_{H^{-1}}.
\]
By proximal nonexpansiveness, the corresponding points satisfy
$\|x^+-y^+\|_{H^{-1}}\le\rho\|x-y\|_{H^{-1}}$.
For any $w\in\partial F_C(x)$, proximal optimality gives
$x=\prox_{\alpha g_C}^{H^{-1}}(x-\alpha H\nabla f(x)+\alpha Hw)$,
so nonexpansiveness also gives $\|x-x^+\|_{H^{-1}}\le\alpha\|w\|_H$.
The subgradient $p=\alpha^{-1}H^{-1}(x-x^+)+\nabla f(x^+)-\nabla f(x)$
belongs to $\partial F_C(x^+)$ by optimality at $x^+$. The gradient-step
bound with $y=x^+$ then yields
\[
 \|p\|_H\le\rho\alpha^{-1}\|x-x^+\|_{H^{-1}}\le\rho\|w\|_H.
\]

\smallskip\noindent
To turn these estimates into an objective-gap bound, fix $\tau>0$ and define
\[
 z_0=x,\qquad z_j=\prox_{\tau F_C}^{H^{-1}}(z_{j-1}),\quad j\ge1.
\]
Let $w_j=\tau^{-1}H^{-1}(z_{j-1}-z_j)\in\partial F_C(z_j)$.
By convexity, $F_C(z_j)+\tau\|w_j\|_H^2\le F_C(z_{j-1})$.
Summing over $j\ge1$ yields
\[
 \tau\sum_{j\ge1}\|w_j\|_H^2\le F_C(x)-F_C^*.
\]
Thus $w_j\to0$. For the corresponding proximal-gradient points $z_j^+$,
choose $p_j\in\partial F_C(z_j^+)$ with $\|p_j\|_H\le\rho\|w_j\|_H$ as above.
Strong convexity gives, for every $z$,
\[
 F_C(z)\ge F_C(z_j^+)+p_j^T(z-z_j^+)
 +\tfrac{\ell}{2}\|z-z_j^+\|_{H^{-1}}^2.
\]
Minimizing the right-hand side gives
$0\le F_C(z_j^+)-F_C^*\le\|p_j\|_H^2/(2\ell)\to0$.
Summing the convexity inequalities and using both contraction estimates
and Cauchy--Schwarz gives
\[
\begin{aligned}
 F_C(z_1^+)-F_C^*
 &\le\sum_{j\ge1}p_j^T(z_j^+-z_{j+1}^+)
 \le\rho^2\tau\sum_{j\ge1}\|w_j\|_H\|w_{j+1}\|_H\\
 &\le\rho^2\tau\sum_{j\ge1}\|w_j\|_H^2
 \le\rho^2\bigl(F_C(x)-F_C^*\bigr),
\end{aligned}
\]
where $\|z_j-z_{j+1}\|_{H^{-1}}=\tau\|w_{j+1}\|_H$.
Since $\|z_1-x\|_{H^{-1}}^2=\tau^2\|w_1\|_H^2\le\tau(F_C(x)-F_C^*)$,
the distance estimate gives $z_1^+\to x^+$ as $\tau\downarrow0$.
Lower semicontinuity of $F_C$ yields \eqref{eq:local-one-step-rate}.
\end{proof}

We use Lemma~\ref{lem:local-one-step-rate} with the metric bounds
that reliable secants give for clipped ratio and NLSF.
\begin{theorem}[Linear objective convergence]\label{thm:strongly-convex-solve}
Let $f$ be twice continuously differentiable on $\mathbb R^d$ and strongly
convex with constant $m_f>0$, so that $\nabla^2 f(x)\succeq m_f I$
for all $x$. Consider the iteration with clipped ratio or NLSF.
Let $B_R=\{x:\|x\|_2\le R\}$ contain the initial
sublevel set of $F$ in its interior. Let $L_R$ bound the largest eigenvalue
of $\nabla^2 f$ on $B_R$. Suppose $O_k=U_k$
for a fixed $0\le\zeta<1$ whenever both secant endpoints lie in $B_R$.
Define
\[
 h_-=\min\!\left\{\lambda_{\min}(H_0),\frac{1}{(1+\zeta)L_R}\right\},
 \qquad
 h_+=\max\!\left\{\lambda_{\max}(H_0),\frac{1}{(1-\zeta)m_f}\right\}.
\]
Set $m_H=m_fh_-$ and $L_H=L_Rh_+$.
Choose constants $0<\underline\alpha\le\overline\alpha<2/L_H$ and take
$\alpha_k\in[\underline\alpha,\overline\alpha]$ for every $k$.
Define $\rho_k=\max\{|1-\alpha_km_H|,|1-\alpha_k L_H|\}$.
Then $h_-I\preceq H_k\preceq h_+I$ and the iterates converge to $x^*$ with
\begin{equation}\label{eq:strongly-convex-solve}
 F(x_{k+1})-F(x^*)\le\rho_k^2\bigl(F(x_k)-F(x^*)\bigr),
 \qquad k\ge0.
\end{equation}
\end{theorem}

\begin{proof}
Strong convexity and closedness of $F$ give a unique minimizer and
compact sublevel sets, so $B_R$ can be chosen as stated.
Suppose $F(x_k)\le F(x_0)$ and $h_-I\preceq H_k\preceq h_+I$,
as holds at $k=0$. Then, on $B_R$,
\[
 m_H H_k^{-1}\preceq m_f I\preceq\nabla^2 f(z)
 \preceq L_R I\preceq L_H H_k^{-1}.
\]
Apply \eqref{eq:local-one-step-rate} with $C=B_R$, $H=H_k$, $\alpha=\alpha_k$,
$\ell=m_H$, $u=L_H$ and $F_C^*=F(x^*)$.
The resulting proximal point $x_k^+$ satisfies $F(x_k^+)\le F(x_k)\le F(x_0)$,
so it lies in the interior of $B_R$. By convexity, it also minimizes
the unrestricted proximal subproblem. Hence $x_{k+1}=x_k^+$ and
\eqref{eq:strongly-convex-solve} follows.

Since $x_k,x_{k+1}\in B_R$, \eqref{eq:path-hessian} gives
$m_f\le D_{i,k}\le L_R$. By \eqref{eq:cross-observation} and reliability,
\[
 \frac{1}{(1+\zeta)L_R}\le\frac{s_{i,k}}{y_{i,k}}
 =\frac{1}{D_{i,k}(1+\varepsilon_{i,k})}\le\frac{1}{(1-\zeta)m_f},
 \qquad i\in U_k .
\]
Both updates place $h_{i,k+1}$ between $h_{i,k}$ and this ratio,
preserving $h_-I\preceq H_{k+1}\preceq h_+I$ and completing the induction.
Since $\rho_k\le\max\{1-\underline\alpha m_H,\overline\alpha L_H-1\}<1$,
strong convexity gives $x_k\to x^*$.
\end{proof}

The theorem requires no coordinate coverage. Since $s_k,y_k\to0$ and
$h_-I\preceq H_k\preceq h_+I$, both amplitude screens eventually give
$U_k=\varnothing$. On fixed quadratics, the calibrated error bound remains
valid after selection ceases. If the updates are projected onto a fixed
log-metric box containing the initial state, the box supplies $h_-$ and
$h_+$ directly. The same convergence bound then holds even when some
selected ratios are inaccurate.

\subsection{Metric calibration and contraction on quadratics}
\label{sec:fixed-coupled-quadratic}
We study what one secant pair reveals about the diagonal metric and how
the updates reach and preserve a prescribed accuracy. We then relate
metric error to contraction and find the best one-step factor for a
prescribed equal-magnitude direction.
Throughout this subsection, $f$ is the fixed quadratic
\[
 f(x)=\tfrac12x^TAx-b^Tx,\qquad A=A^T\succ0.
\]
Set $D=\diag(D_i)$ with $D_i=A_{ii}>0$. Van der Sluis
\cite{VanderSluis1969} showed that
\[
 \kappa_2(D^{-1/2}AD^{-1/2})
 \le d\min_{S\in\mathcal D_+}\kappa_2(SAS),
\]
where $\mathcal D_+$ denotes the set of positive diagonal matrices.
Gao et al.~\cite{GaoQuUdellYe2026} use matrix--vector products to find
approximately optimal scalings for this problem. The displayed bound
leads us to take $D^{-1}$ as the target metric and define the relative
row coupling and log-metric error by
\[
 r=r(A)=\max_i\frac{\sum_{j\ne i}|A_{ij}|}{A_{ii}},\qquad
 M_k=\max_i|u_{i,k}+\log D_i|.
\]

The direct ratio inverts the one-product diagonal estimate $(As)_i/s_i$
\cite{Bekas2007}, which gives the row sums used in preconditioning for
$s=\mathbf{1}$ \cite{CioacaEtAl2012}. Related results give probabilistic
diagonal error bounds \cite{HallmanIpsenSaibaba2023} and query bounds for
fixed-sparsity Frobenius approximation \cite{AmselEtAl2026}.
Since different diagonals can give the same $As$, we seek the best
direction and worst-case accuracy for estimating $D^{-1}$ from one pair
with a known row-coupling bound.

\begin{proposition}[Optimal accuracy from a single secant pair]
\label{prop:single-secant-optimality}
Let $d\ge2$, $0<\bar r<1$ and
$\mathcal A_{\bar r}=\{A=A^T\succ0:r(A)\le\bar r\}$.
Fix a nonzero direction $s$ before observing $y=As$. Set
$q=\max_i|s_i|/\min_i|s_i|$, with $q=+\infty$ if $\min_i|s_i|=0$.
Among all deterministic positive diagonal estimates based only on
$s$, $As$ and $\bar r$, the minimax log-metric error is
\[
 \inf_{\widehat h}\sup_{A\in\mathcal A_{\bar r}}
 \max_i\left|\log\bigl(\widehat h_i(s,As,\bar r)A_{ii}\bigr)\right|
 =\begin{cases}
 \artanh(\bar r q),&\bar r q<1,\\
 +\infty,&\bar r q\ge1.
 \end{cases}
\]
\end{proposition}

\begin{proof}
If $s_i=0$ for any $i$, varying $A_{ii}$ over positive values in a
diagonal matrix leaves $As$ unchanged and gives unbounded error.
Henceforth $q<\infty$.
Suppose $p=\bar r q<1$. By \eqref{eq:cross-observation},
$|y_i/(A_{ii}s_i)-1|\le p$, so
\[
 (1-p)\frac{s_i}{y_i}\le\frac1{A_{ii}}\le(1+p)\frac{s_i}{y_i},
 \qquad i=1,\ldots,d.
\]
The geometric midpoint $\widehat h_i^*=\sqrt{1-p^2}\,s_i/y_i$
has log-metric error at most $\artanh(p)$.

For the lower bound, permuting coordinates, changing their signs and
scaling $s$ preserve the estimation problem. We may thus take the first
two entries of $s$ to be $1$ and $q$. For $t\in\{-p,p\}$, form $A_t$
with leading block
\[
 \begin{pmatrix}
 (1+t)^{-1}&b_t\\
 b_t&C-b_t/q
 \end{pmatrix},
 \qquad b_t=\frac{t}{q(1+t)},
 \qquad
 C>\max_{t\in\{-p,p\}}\left(\frac{b_t}{q}+\frac{|b_t|}{\bar r}\right),
\]
and the identity on the remaining coordinates, with zero coupling
between the blocks. The first row has relative coupling $\bar r$ and
the second has coupling below $\bar r$. Both matrices have positive
diagonals and are strictly diagonally dominant, hence belong to
$\mathcal A_{\bar r}$.
They give the same $A_ts$, whose first two entries are $1$ and $Cq$.
The reciprocal of $(A_t)_{11}$ is $1+t$.
Since $\widehat h_1$ must be identical for both matrices,
\[
 \max_{t\in\{-p,p\}}
 |\log\widehat h_1-\log(1+t)|
 \ge\tfrac12\log\frac{1+p}{1-p}=\artanh(p).
\]
If $\bar r q\ge1$, take $0<r'<1/q$ and use the same construction with
$r'$ in place of $\bar r$. Since $\mathcal A_{r'}\subseteq\mathcal A_{\bar r}$,
the minimax error is at least $\artanh(r'q)$, which diverges as $r'\uparrow1/q$.
\end{proof}

The construction with $t=-p$ also shows that the direct ratio $s_i/y_i$
has worst-case log error $-\log(1-p)$ for $p=\bar r q<1$.
Both this error and the minimax error increase with $q$ for $\bar r q<1$.
We therefore initialize with an equal-magnitude direction ($q=1$),
which gives the smallest minimax error $\artanh(\bar r)$.
The direct ratio used by both updates
recovers $1/A_{ii}$ when $y_i=A_{ii}s_i$, and for equal-magnitude directions
its worst-case error exceeds the minimax value by
$-\tfrac12\log(1-\bar r^2)=O(\bar r^2)$ as $\bar r\to0$.

Suppose a known upper bound $\bar r$ on $r$ satisfies $r\le\bar r\le\eta\zeta$
with $0<\eta\le1$ and $0<\zeta<1$.
Since $y_k=As_k$, $R_{i,k}\le r\le\eta\zeta$, and $U_k\subseteq\mathcal R_k(\eta)$,
Proposition~\ref{prop:offline-suff} gives $O_k=U_k$ for clipped ratio and NLSF.
We bound the number of updates needed when the same reliable pair is reused.

\begin{proposition}[Initial accuracy and its preservation]
\label{prop:coupled-calibration}
To initialize the metric, start from $u_0=0$ and choose $s=\tau\sigma$,
where $\tau>0$ and $\sigma\in\{-1,1\}^d$.
Set $y=\nabla f(x_0+s)-\nabla f(x_0)=As$.

\emph{Clipped ratio.} Take $\tau\ge\epsilon_{\rm norm}$.
For any $\delta\ge\beta(\zeta)$, set $\mu=\kappa_{\log}$ with
$0<\kappa_{\log}<\infty$.

\emph{NLSF.} Take $\tau$ such that $2\sqrt{s_i y_i}>\epsilon_{\rm norm}$
for every $i$. For any $\delta>\beta(\zeta)$, set
$\mu=\mu_\delta^\zeta$ from \eqref{eq:nlsf-mu-main} with
$0<\lambda_0\le\lambda_k\le2$.

By reusing $(s,y)$, either update attains $M_k\le\delta$ within
\[
 N=\left\lceil\frac{(M_0-\delta)_+}{\mu}\right\rceil
 \le\left\lceil
 \frac{\bigl(\max_i|\log(s_i/y_i)|+\beta(\zeta)-\delta\bigr)_+}{\mu}
 \right\rceil
\]
calls. Subsequent updates using exact secants preserve $M_k\le\delta$.
\end{proposition}

\begin{proof}
Since $|s_i|=\tau$ for all $i$, $\mathcal R_k(\eta)=\{1,\ldots,d\}$ at
each reuse. Also,
$s_i y_i=\tau^2(D_i+\sum_{j\ne i}A_{ij}\sigma_i\sigma_j)
\ge\tau^2D_i(1-r)>0$.
The amplitude bounds $|s_i|+|y_i|>\tau$ and
$a_i(v)\ge 2\sqrt{s_i y_i}$ ensure full selection at each reuse.
All selected ratios are reliable, so \eqref{eq:ratio-onestep} with $u_0=0$ gives
$M_0\le\max_i|\log(s_i/y_i)|+\beta(\zeta)$.

For the stated $\delta$ and $\mu$, Propositions~\ref{prop:clipped-ratio-coordinate}
and~\ref{prop:nlsf-safeguarded} give $M_{k+1}\le\max\{\delta,M_k-\mu\}$.
Thus $M_N\le\max\{\delta,M_0-N\mu\}\le\delta$.
For subsequent exact secants $y_k=As_k$, we still have $O_k=U_k$.
Hence \eqref{eq:ratio-onestep} gives
$|q_{i,k}|\le\beta(\zeta)$ on $U_k$.
By \eqref{eq:clipped-ratio-update} and \eqref{eq:nlsf-return},
$|t_{i,k+1}|\le\max\{|t_{i,k}|,|q_{i,k}|\}$ for $i\in U_k$. Hence
\[
 M_{k+1}\le\max\{M_k,\beta(\zeta)\}\le\delta
 \qquad\text{if }M_k\le\delta.
\]
\end{proof}

The metric error bound in Proposition~\ref{prop:coupled-calibration}
controls the scaled Hessian spectrum.

\Needspace{5\baselineskip}
\begin{proposition}[Spectral bounds and contraction]
\label{prop:coupled-energy}
Suppose $r<1$ and $M_k\le\bar\Delta$ for all $k$, with $\bar\Delta\ge0$.
Define $B_k=H_k^{1/2}AH_k^{1/2}$ and
\begin{equation}\label{eq:calibrated-spectral-bounds}
 \ell_{\rm sp}=e^{-\bar\Delta}(1-r),\qquad
 u_{\rm sp}=e^{\bar\Delta}(1+r),\qquad K=\frac{u_{\rm sp}}{\ell_{\rm sp}}.
\end{equation}
Then $\sigma(B_k)\subseteq[\ell_{\rm sp},u_{\rm sp}]$ and $\kappa_2(B_k)\le K$.
For $0<\alpha_k<2/u_{\rm sp}$, define
\begin{equation}\label{eq:scaled-contraction-factor}
 \rho_k=\max\{|1-\alpha_k\ell_{\rm sp}|,|1-\alpha_k u_{\rm sp}|\}.
\end{equation}
Then
\begin{equation}\label{eq:coupled-composite-rate}
 F(x_{k+1})-F(x^*)\le\rho_k^2\bigl(F(x_k)-F(x^*)\bigr).
\end{equation}
For $g=0$, we have $x^*=A^{-1}b$ and
\begin{equation}\label{eq:coupled-energy}
 \|x_{k+1}-x^*\|_A\le\rho_k\|x_k-x^*\|_A.
\end{equation}
\end{proposition}

\begin{proof}
Since $\|D^{-1}A-I\|_\infty=r$, every eigenvalue $\lambda$ of $D^{-1}A$
satisfies $|\lambda-1|\le r$. The similar symmetric matrix satisfies
\[
 (1-r)I\preceq D^{-1/2}AD^{-1/2}\preceq(1+r)I.
\]
The bound on $M_k$ gives $e^{-\bar\Delta}I\preceq DH_k\preceq e^{\bar\Delta}I$.
Multiplying the displayed inequalities on both sides by
$D^{1/2}H_k^{1/2}$ gives
\[
 \ell_{\rm sp}I\preceq(1-r)DH_k
 \preceq B_k\preceq(1+r)DH_k\preceq u_{\rm sp}I.
\]
These inequalities give the spectral and condition-number bounds.

Applying \eqref{eq:local-one-step-rate} on $\mathbb R^d$ with $H=H_k$,
$\alpha=\alpha_k$ and these spectral bounds gives \eqref{eq:coupled-composite-rate}.

\smallskip\noindent
When $g=0$, $Ax^*=b$ gives $f(x)-f(x^*)=\tfrac12\|x-x^*\|_A^2$,
which yields \eqref{eq:coupled-energy}.
\end{proof}

Table~\ref{tab:step-size-rules} lists step-size rules for
Proposition~\ref{prop:coupled-energy}.

\begingroup
\setlength{\intextsep}{8pt plus 2pt minus 2pt}
\begin{table}[!ht]
\centering\small\renewcommand{\arraystretch}{1.35}\setlength{\tabcolsep}{4pt}
\caption{Step-size rules for a common spectral enclosure $[\ell,u]$ of $B_k$,
with $0<\ell\le u$. The bounds on $\rho_k$ follow from
\eqref{eq:scaled-contraction-factor} using these endpoints.}
\label{tab:step-size-rules}
\begin{tabular*}{\textwidth}{@{\extracolsep{\fill}}lccc@{}}
\hline
Rule & $\alpha_k$ & Bound on $\rho_k$ & Sufficient condition\\
\hline
Spectral step & $\dfrac{2}{\ell+u}$ & $\dfrac{u-\ell}{u+\ell}$ & $0<\ell\le u$\\[3pt]
Unit step & $1$ & $\max\{1-\ell,u-1\}$ & $u<2$\\[3pt]
BB1 step & $\dfrac{s_{k-1}^T H_k^{-1}s_{k-1}}{s_{k-1}^Ty_{k-1}}$
& $u/\ell-1$ & $u/\ell<2$\\[3pt]
\hline
\end{tabular*}
\end{table}
\endgroup

The spectral step minimizes \eqref{eq:scaled-contraction-factor}. For the calibrated
radius $\bar\Delta=\delta$, \eqref{eq:calibrated-spectral-bounds} gives
$K=e^{2\delta}(1+r)/(1-r)$ and $\rho_k=(K-1)/(K+1)$.
For $g=0$ and $K<\kappa_2(A)$, this bound improves on the optimal scalar
Richardson factor $(\kappa_2(A)-1)/(\kappa_2(A)+1)$ for identity scaling \cite{Saad2003}.

For $k\ge1$ and $s_{k-1}\ne0$, the BB1 step
\cite{ChenChenTangYang2026,MartinezPilottaRaydan2005} is the reciprocal Rayleigh quotient of $B_k$ at $H_k^{-1/2}s_{k-1}$
since $y_{k-1}=As_{k-1}$. Thus $\alpha_k\in[1/u,1/\ell]$.
For first-step contraction, choose $0<\alpha_0<2/u$.

In the single-pair setting of Proposition~\ref{prop:single-secant-optimality},
we now determine the best possible one-step contraction.

\begin{proposition}[Optimal one-step contraction from a single secant pair]
\label{prop:single-secant-contraction}
Let $g=0$, $d\ge2$ and $0<\bar r<1$. Fix a nonzero equal-magnitude
direction $s$ before observing $y=As$. Among deterministic rules that
choose a positive diagonal effective inverse metric $P=\alpha H$ using
only $(s,y,\bar r)$, the optimal worst-case energy-norm contraction
factor for one gradient step is
\begin{equation}\label{eq:single-secant-contraction}
 \inf_{P}\sup_{A\in\mathcal A_{\bar r}}\|I-PA\|_A
 =\frac{2\bar r}{1+\bar r^2},
\end{equation}
where $\|\cdot\|_A$ is the operator norm induced by the $A$-norm.
\end{proposition}

\begin{proof}
Write $R=(1+\bar r)/(1-\bar r)$ and $H_{\rm ratio}=\diag(s_i/y_i)$.
For $h_i=s_i/y_i$, the bounds
$(1+\bar r)^{-1}\le D_i h_i\le(1-\bar r)^{-1}$ follow from the
equal-magnitude secant estimate. The bounds on $B_k$ in the proof of
Proposition~\ref{prop:coupled-energy} give $\sigma(B_k)\subseteq[R^{-1},R]$
for $H_k=H_{\rm ratio}$. The spectral step $\alpha_*=2/(R+R^{-1})$ gives
$P_*=\alpha_*H_{\rm ratio}=\frac{1-\bar r^2}{1+\bar r^2}H_{\rm ratio}$
and a factor of at most $(R-R^{-1})/(R+R^{-1})=2\bar r/(1+\bar r^2)$.

For the lower bound, as in the proof of
Proposition~\ref{prop:single-secant-optimality}, we may assume $s=\mathbf{1}$
by changing signs and rescaling. The same block construction with
$q=C=1$ and $t=\pm\bar r$ gives $A_\pm$. Both leading rows have positive diagonal
entries and relative coupling $\bar r<1$, so $A_\pm\in\mathcal A_{\bar r}$.
They satisfy $A_+s=A_-s=s$, so the rule must return the same $P$.
For $z=(1,-1,0,\ldots,0)^T$, we have $A_+z=R^{-1}z$
and $A_-z=Rz$. Since $\|I-PA\|_A=\|I-A^{1/2}PA^{1/2}\|_2$, the
Rayleigh quotients at $z$ give, with $a=z^TPz/\|z\|_2^2$,
\[
 \max_{\pm}\|I-PA_\pm\|_{A_\pm}
 \ge\max\{|1-a/R|,|1-aR|\}
 \ge\frac{R-R^{-1}}{R+R^{-1}}.
\]
The last bound is obtained by balancing the two endpoint errors over
$a>0$.
\end{proof}

For a prescribed equal-magnitude direction, the geometric midpoint from
Proposition~\ref{prop:single-secant-optimality} attains the minimax
log-metric error $\bar\Delta=\artanh(\bar r)=\tfrac12\log R$ over
$\mathcal A_{\bar r}$.
Using $\bar r$ in Proposition~\ref{prop:coupled-energy}, the spectral step gives
\[
 K=e^{2\bar\Delta}R=R^2,\qquad
 \frac{K-1}{K+1}=\frac{2\bar r}{1+\bar r^2}.
\]
This factor is the minimax value in \eqref{eq:single-secant-contraction}.
The midpoint is $cH_{\rm ratio}$ with $c=\sqrt{1-\bar r^2}$, so its spectral
step $\alpha_*/c$ yields the same $P_*=\alpha_*H_{\rm ratio}$.

\subsection{Convergence on a quadratic-plus-quartic model}
\label{sec:quartic-local}
Throughout this subsection, $f$ has the form
\begin{equation}\label{eq:quartic-model}
 f(x)=\tfrac12x^TAx-b^Tx+\tfrac14\sum_i\beta_i x_i^4,
\end{equation}
where $A=A^T$ has positive diagonal and $\beta_i\ge0$.
Set $r_i=\sum_{j\ne i}|A_{ij}|/A_{ii}$ and $r=\max_i r_i$.
The following proposition characterizes when the secant-ratio error on
$\mathcal R_k(\eta)$ is bounded by $\zeta$ for every secant pair.

\Needspace{6\baselineskip}
\begin{proposition}[Reliability criterion]\label{prop:offline-family}
Fix $\eta\in(0,1]$ and $\zeta\in[0,1)$.
The following statements are equivalent.
\begin{enumerate}
\item For every $k\ge0$, $x_k\in\mathbb R^d$ and $s_k\ne0$, the exact
secant pair $(s_k,\nabla f(x_k+s_k)-\nabla f(x_k))$ satisfies
$|\varepsilon_{i,k}|\le\zeta$ for every $i\in\mathcal R_k(\eta)$.
\item $r\le\eta\zeta$.
\end{enumerate}
\end{proposition}

\begin{proof}
\emph{(2) $\Rightarrow$ (1).} Since $\nabla^2 f(x)=A+3\diag(\beta_i x_i^2)$, the off-diagonal
entries of $\bar G_k$ are those of $A$ and $(\bar G_k)_{ii}\ge A_{ii}$.
Thus $R_{i,k}\le r_i\le\eta\zeta$ for every pair, and
Proposition~\ref{prop:offline-suff} gives (1).

\emph{(1) $\Rightarrow$ (2).} Suppose $r_{i_0}>\eta\zeta$. Take $x_0=0$ and
$s_{j,0}=\tau\sgn(A_{i_0j})$ for $j\ne i_0$, with
$s_{i_0,0}=\eta\tau$ and $\tau>0$. The row has a nonzero off-diagonal entry,
so $\|s_0\|_\infty=\tau$ and $i_0\in\mathcal R_0(\eta)$.
Along $[0,s_0]$, $(\bar G_0)_{i_0i_0}=A_{i_0i_0}
+3\beta_{i_0}\eta^2\tau^2\int_0^1 t^2\,dt=A_{i_0i_0}+\beta_{i_0}\eta^2\tau^2$.
By the choice of signs in $s_0$ and \eqref{eq:cross-observation},
\[
 \varepsilon_{i_0,0}
 =\frac{\sum_{j\ne i_0}|A_{i_0j}|}{\eta(A_{i_0i_0}+\beta_{i_0}\eta^2\tau^2)}
 \longrightarrow \frac{r_{i_0}}{\eta}>\zeta
 \qquad(\tau\downarrow0).
\]
This contradicts (1) for sufficiently small $\tau$.
\end{proof}

For the convergence results, assume $A\succ0$. If $r\le\eta\zeta$,
Proposition~\ref{prop:offline-family} guarantees reliability on every
selected coordinate.
Theorem~\ref{thm:strongly-convex-solve} therefore applies with
$m_f=\lambda_{\min}(A)$ and $L_R=\lambda_{\max}(A)+3R^2\max_i\beta_i$ on $B_R$.

Define the Hessian at the minimizer and the corresponding log-metric error by
\[
 A_*=\nabla^2f(x^*)=A+3\diag(\beta_i(x_i^*)^2),\qquad
 M_{*,k}=\max_i|u_{i,k}+\log (A_*)_{ii}|.
\]
On a fixed quadratic, $A_*=A$ and $M_{*,k}=M_k$. For the quartic model,
we show that near the minimizer the updates also preserve an initially
accurate diagonal scaling and give a local contraction factor.

\Needspace{10\baselineskip}
\begin{proposition}[Local contraction]\label{prop:quartic-local}
Suppose $r\le\eta\zeta$, with $0<\eta\le1$ and $0\le\zeta<1$.
Fix $\bar\Delta>\beta(\zeta)$ and use $\ell_{\rm sp}$ and $u_{\rm sp}$
in \eqref{eq:calibrated-spectral-bounds}.
Choose $0<\underline\alpha\le\overline\alpha<2/u_{\rm sp}$ and define
\[
 \rho=\max\{1-\underline\alpha\ell_{\rm sp},
              \overline\alpha u_{\rm sp}-1\}.
\]
Fix $\bar\rho\in(\rho,1)$. Write $m_*=\lambda_{\min}(A_*)$,
$a=\|x^*\|_\infty$, $\beta_{\max}=\max_i\beta_i$ and
$\gamma=\bar\Delta-\beta(\zeta)$. Choose $\varepsilon_H$ and $R_\infty$ with
\[
 0<\varepsilon_H\le m_*\min\!\left\{
 \frac{\bar\rho-\rho}{\overline\alpha u_{\rm sp}},1-e^{-\gamma}\right\},
 \qquad
 R_\infty=\sqrt{a^2+\frac{\varepsilon_H}{3\beta_{\max}}}-a
 \quad(\beta_{\max}>0).
\]
For $\beta_{\max}=0$, any $R_\infty>0$ suffices.
Assume $M_{*,0}\le\bar\Delta$ and
$F(x_0)-F(x^*)<\tfrac12(m_*-\varepsilon_H)R_\infty^2$.
If $\alpha_k\in[\underline\alpha,\overline\alpha]$ for all $k$, then
$M_{*,k}\le\bar\Delta$ for all $k$ and the objective gaps satisfy
\begin{equation}\label{eq:quartic-local-composite}
 F(x_{k+1})-F(x^*)\le\bar\rho^2\bigl(F(x_k)-F(x^*)\bigr).
\end{equation}

For separable $g$, the initial conditions can instead be
$M_{*,0}\le\bar\Delta$ and $\|x_0-x^*\|_\infty\le R_\infty$,
and we also have $\|x_{k+1}-x^*\|_\infty\le\bar\rho\|x_k-x^*\|_\infty$.
For $g=0$, we further have
\begin{equation}\label{eq:quartic-local-contraction}
 \|x_{k+1}-x^*\|_{A_*}\le\bar\rho\|x_k-x^*\|_{A_*}.
\end{equation}
\end{proposition}

\Needspace{5\baselineskip}
\begin{proof}
Let $C_R=\{x:\|x-x^*\|_\infty\le R_\infty\}$ and
$\vartheta=\varepsilon_H/m_*\in(0,1)$. Since $\nabla^2f(x)-A_*$ is
diagonal, the choice of $R_\infty$ gives
\[
\begin{aligned}
 \|\nabla^2f(x)-A_*\|_2
 &=\|\nabla^2f(x)-A_*\|_\infty=3\max_i\beta_i|x_i^2-(x_i^*)^2|\\
 &\le3\beta_{\max}R_\infty(2a+R_\infty)\le\varepsilon_H,
 \quad\forall x\in C_R.
\end{aligned}
\]
Since $A_*\succeq m_*I$, this gives
\[
 (1-\vartheta)A_*\preceq\nabla^2f(x)\preceq(1+\vartheta)A_*
 \qquad\forall x\in C_R.
\]
Using $0\in\nabla f(x^*)+\partial g(x^*)$ and convexity of $g$, we obtain
\[
 F(x)-F(x^*)\ge\tfrac12(1-\vartheta)\|x-x^*\|_{A_*}^2
 \ge\tfrac12(m_*-\varepsilon_H)\|x-x^*\|_\infty^2,
 \qquad\forall x\in C_R.
\]
Under the objective-gap condition, suppose $F(x)\le F(x_0)$ and
$\|x-x^*\|_\infty\ge R_\infty$. The segment $[x^*,x]$ meets $\partial C_R$
at a point $w$ with $F(w)\le F(x_0)$ by convexity. Then
\[
 \tfrac12(m_*-\varepsilon_H)R_\infty^2\le F(w)-F(x^*)
 \le F(x_0)-F(x^*)<\tfrac12(m_*-\varepsilon_H)R_\infty^2,
\]
a contradiction. Hence $\{x:F(x)\le F(x_0)\}\subset\operatorname{int} C_R$.

\smallskip\noindent
Inductively, let $x_k\in C_R$, $M_{*,k}\le\bar\Delta$ and, under the
objective-gap condition, $F(x_k)\le F(x_0)$. Write $D_i^*=(A_*)_{ii}$.
The row coupling of $A_*$ is at most $r$, so the spectral estimate of
Proposition~\ref{prop:coupled-energy} gives
\[
 \ell_{\rm sp}H_k^{-1}\preceq A_*\preceq u_{\rm sp}H_k^{-1},
 \qquad \|H_k\|_\infty\le u_{\rm sp}/m_*.
\]
The Hessian bounds on $C_R$ thus hold in the $H_k^{-1}$-metric
with $\ell=(1-\vartheta)\ell_{\rm sp}$ and $u=(1+\vartheta)u_{\rm sp}$.
For $\alpha_k\in[\underline\alpha,\overline\alpha]$,
\[
 \max\{|1-\alpha_k\ell|,|1-\alpha_k u|\}
 \le\rho+\overline\alpha u_{\rm sp}\vartheta\le\bar\rho<1.
\]
Let $z=\prox_{\alpha_k g_{C_R}}^{H_k^{-1}}(x_k-\alpha_k H_k\nabla f(x_k))$.
Since $\alpha_k<2/u$ and $F_{C_R}^*=F(x^*)$,
Lemma~\ref{lem:local-one-step-rate} gives
$F(z)-F(x^*)\le\bar\rho^2(F(x_k)-F(x^*))$.
Under the objective-gap condition, $F(z)\le F(x_k)\le F(x_0)$ puts $z$
in the interior of $C_R$.

\smallskip\noindent
For separable $g$, put $e_k=x_k-x^*$ and use Taylor's formula
\[
 \nabla f(x_k)-\nabla f(x^*)=(A_*+\Delta A_k)e_k,\qquad
 \Delta A_k=\int_0^1(\nabla^2 f(x^*+\tau e_k)-A_*)\,d\tau .
\]
The two norm bounds for $\nabla^2 f-A_*$ also hold for $\Delta A_k$.
Since $h_{i,k}D_i^*\in[e^{-\bar\Delta},e^{\bar\Delta}]$,
\[
\begin{aligned}
 \|I-\alpha_k H_k A_*\|_\infty
 &\le\max_i\{|1-\alpha_k h_{i,k}D_i^*|+\alpha_k h_{i,k}r D_i^*\}\\
 &\le\max\{1-\alpha_k\ell_{\rm sp},\alpha_k u_{\rm sp}-1\}\le\rho.
\end{aligned}
\]
Since $g_{C_R}$ is separable and $H_k$ is diagonal, the proximal map is
nonexpansive in the maximum norm. Using
$x^*=\prox_{\alpha_k g_{C_R}}^{H_k^{-1}}(x^*-\alpha_k H_k\nabla f(x^*))$,
\[
\begin{aligned}
 \|z-x^*\|_\infty
 &\le\|(I-\alpha_k H_k(A_*+\Delta A_k))e_k\|_\infty\\
 &\le(\rho+\overline\alpha u_{\rm sp}\vartheta)\|e_k\|_\infty
 \le\bar\rho\|e_k\|_\infty<R_\infty.
\end{aligned}
\]

\smallskip\noindent
In both cases $z\in\operatorname{int} C_R$, so $z=x_{k+1}$ by the
interiority argument of Theorem~\ref{thm:strongly-convex-solve}.
The contraction preserves the respective initialization bound.
Along $[x_k,x_{k+1}]\subset C_R$, \eqref{eq:path-hessian} gives
$|D_{i,k}-D_i^*|\le\varepsilon_H$. Since $D_i^*\ge m_*$ and
$\vartheta\le1-e^{-\gamma}$,
\[
 e^{-\gamma}\le D_{i,k}/D_i^*\le2-e^{-\gamma}\le e^\gamma.
\]
For $i\in U_k$, Proposition~\ref{prop:offline-family} and
\eqref{eq:ratio-onestep} give $|q_{i,k}|\le\beta(\zeta)$, hence
\[
 |\log((s_{i,k}/y_{i,k})D_i^*)|
 \le |q_{i,k}|+|\log(D_i^*/D_{i,k})|\le\beta(\zeta)+\gamma.
\]
By \eqref{eq:clipped-ratio-update} and \eqref{eq:nlsf-return}, the new
log entry lies between the old one and the log ratio on $U_k$ and
is unchanged elsewhere. Thus
\[
 M_{*,k+1}\le\max\{M_{*,k},\beta(\zeta)+\gamma\}\le\bar\Delta.
\]
This closes the induction for both cases.

For $g=0$, $\nabla f(x^*)=0$, so $e_{k+1}=(I-\alpha_kH_k(A_*+\Delta A_k))e_k$.
Put $Q_{*,k}=A_*^{1/2}H_kA_*^{1/2}$. Its spectrum lies in
$[\ell_{\rm sp},u_{\rm sp}]$, so $\|I-\alpha_kQ_{*,k}\|_2\le\rho$ and
$\|Q_{*,k}\|_2\le u_{\rm sp}$.
Using $\|A_*^{-1/2}\Delta A_k A_*^{-1/2}\|_2\le\varepsilon_H/m_*=\vartheta$,
\[
\begin{aligned}
 \|e_{k+1}\|_{A_*}
 &\le\bigl(\|I-\alpha_kQ_{*,k}\|_2+\alpha_k\|Q_{*,k}\|_2
 \|A_*^{-1/2}\Delta A_k A_*^{-1/2}\|_2\bigr)\|e_k\|_{A_*}\\
 &\le(\rho+\overline\alpha u_{\rm sp}\vartheta)\|e_k\|_{A_*}
 \le\bar\rho\|e_k\|_{A_*}.
\end{aligned}
\]
\end{proof}

For the spectral and unit steps in Table~\ref{tab:step-size-rules}, take
$\underline\alpha=\overline\alpha=\alpha_k$ with $\ell=\ell_{\rm sp}$ and
$u=u_{\rm sp}$. The spectral step is admissible, and the unit step is
admissible if $u_{\rm sp}<2$.
The corresponding bound in the table gives $\rho$ in
Proposition~\ref{prop:quartic-local}.

For the BB1 step, suppose $K<2$ and $0<\alpha_0<2/u_{\rm sp}$. Choose
$[\underline\alpha,\overline\alpha]\subset(0,2/u_{\rm sp})$ whose interior
contains $\alpha_0$ and $[1/u_{\rm sp},1/\ell_{\rm sp}]$. In
Proposition~\ref{prop:quartic-local}, choose $\varepsilon_H$ small enough that
\[
 \left[\frac{1}{(1+\vartheta)u_{\rm sp}},\frac{1}{(1-\vartheta)\ell_{\rm sp}}\right]
 \subseteq[\underline\alpha,\overline\alpha],
 \qquad \vartheta=\varepsilon_H/m_*.
\]
If $\alpha_k\in[\underline\alpha,\overline\alpha]$, the induction step in the
proof of Proposition~\ref{prop:quartic-local} preserves the objective-gap
or distance condition and gives $x_{k+1}\in C_R$ and $M_{*,k+1}\le\bar\Delta$.
Averaging the Hessian along $[x_k,x_{k+1}]$ then puts the spectrum of
$H_{k+1}^{1/2}\bar G_kH_{k+1}^{1/2}$ in
$[(1-\vartheta)\ell_{\rm sp},(1+\vartheta)u_{\rm sp}]$.
The Rayleigh quotient argument following Table~\ref{tab:step-size-rules} gives
$\alpha_{k+1}\in[\underline\alpha,\overline\alpha]$ when $s_k\ne0$,
completing the induction. If $s_k=0$, then $0\in\partial F(x_k)$, so $x_k=x^*$.

\section{Numerical experiments}\label{sec:registered-quadratics}
We test the finite-entry and tracking bounds, then compare success counts
and gradient costs on synthetic problems. On real-data problems, we compare
total matrix--vector product costs including metric acquisition.

All experiments were run under Linux on an AWS m8g.4xlarge instance with
an ARM Neoverse-V2 processor (16 logical cores) and 61.65 GiB of memory.

\subsection{Finite entry and tracking}\label{sec:controlled-main}
This experiment tests Theorem~\ref{thm:entrance} using prescribed targets
and secant pairs, independently of an optimization objective.
Settings A--E vary secant error, coordinate coverage and target
drift as listed in Table~\ref{tab:verification-matrix}.
Both updates receive identical inputs and initial states over 20 seeds
and 400 calls per seed in dimension eight. Initial log targets and log
metrics are drawn uniformly from $[-4,4]^8$ and $[-6,6]^8$, respectively.
NLSF uses $\lambda_k=3/2$ and clipped ratio uses $\kappa_{\log}=2$,
with $\delta=\beta(\zeta)+1/2$.

For these prescribed pairs, we use the target $D_{i,k}$ in place of
$(\bar G_k)_{ii}$ in the first expression of \eqref{eq:cross-observation}.
In settings A--E, we generate the components selected for update as
\[
 y_{i,k}=D_{i,k}s_{i,k}(1+\varepsilon_{i,k}),
 \qquad |\varepsilon_{i,k}|\le\zeta,
\]
so $O_k=U_k$.
For $L=1$, every coordinate is selected at each call.
For $L=3$, coordinates are selected cyclically so that all eight
coordinates are covered within three calls.
The log-target increments have infinity norm at most $\omega/2$.
The bound \eqref{eq:tracking} holds from the entry call $N_*$ in \eqref{eq:count}.
For A--E, we record the first observed call
with $M_k\le\delta+L\omega$ and the largest $M_k$ from that call onward.

Setting F uses a fixed target and full selection, as in setting B.
After 200 calls, we perturb the first two calls in each subsequent block of
50 by setting $y_{i,k}=10^{-12}s_{i,k}e^{-u_{i,0}}$.
Each 50-call block has at most two unreliable calls, so
Corollary~\ref{cor:intermittent-frequency} applies with $L=50$, $m=48$,
$h=2$ and $V=0$. We record the first call from
which $M_k\le\delta+C$ holds through call 400 and the largest $M_k$ over
calls 50--400.

\begingroup
\setlength{\intextsep}{6pt plus 2pt minus 2pt}
\begin{table}[!htbp]
\centering\small\renewcommand{\arraystretch}{0.92}
\setlength{\tabcolsep}{5pt}
\caption{Entry and tracking results for settings A--F.
Call counts and observed errors are maxima over 20 seeds.}
\label{tab:verification-matrix}
\begin{tabular*}{\textwidth}{@{\extracolsep{\fill}}lccc@{\hspace{12pt}}cc@{\hspace{12pt}}cc@{}}
\multicolumn{8}{c}{\textbf{(a) Entry calls}}\\[3pt]
\hline
 & & & & \multicolumn{2}{c}{NLSF}
 & \multicolumn{2}{c}{clipped ratio}\\
setting & $\zeta$ & $L$ & $\omega$
 & bound & observed & bound & observed\\
\hline
A & 0 & 1 & 0 & 10 & 7 & 5 & 5\\
B & 0.2 & 1 & 0 & 10 & 6 & 5 & 5\\
C & 0.2 & 3 & 0 & 33 & 18 & 15 & 14\\
D & 0.2 & 1 & 0.035 & 10 & 6 & 5 & 5\\
E & 0.2 & 3 & 0.006 & 30 & 17 & 15 & 14\\
\hline
\noalign{\smallskip}
\multicolumn{8}{c}{\textbf{(b) Maximum tracking error}}\\[3pt]
\hline
\multicolumn{4}{c}{} & \multicolumn{4}{c}{observed}\\
\multicolumn{2}{c}{setting} & \multicolumn{2}{c}{bound}
 & \multicolumn{2}{c}{NLSF} & \multicolumn{2}{c}{clipped ratio}\\
\hline
\multicolumn{2}{c}{A} & \multicolumn{2}{c}{0.5000} & \multicolumn{2}{c}{0.4868} & \multicolumn{2}{c}{0.4862}\\
\multicolumn{2}{c}{B} & \multicolumn{2}{c}{0.7231} & \multicolumn{2}{c}{0.7225} & \multicolumn{2}{c}{0.7117}\\
\multicolumn{2}{c}{C} & \multicolumn{2}{c}{0.7231} & \multicolumn{2}{c}{0.7029} & \multicolumn{2}{c}{0.7088}\\
\multicolumn{2}{c}{D} & \multicolumn{2}{c}{0.7581} & \multicolumn{2}{c}{0.7349} & \multicolumn{2}{c}{0.6679}\\
\multicolumn{2}{c}{E} & \multicolumn{2}{c}{0.7411} & \multicolumn{2}{c}{0.6921} & \multicolumn{2}{c}{0.6825}\\
\hline
\end{tabular*}
\par\medskip
\begin{tabular*}{\textwidth}{@{\extracolsep{\fill}}lccrrrr@{}}
\multicolumn{7}{c}{\textbf{(c) Entry and tracking in setting F}}\\[3pt]
\hline
update & $C$ & $\Gamma$ & entry bound & observed entry & radius $\delta+C$ & max. error\\
\hline
clipped ratio & 4 & 92.0000 & 50 & 3 & 4.7231 & 4.2194\\
NLSF & 3 & 40.7982 & 50 & 4 & 3.7231 & 3.2032\\
\hline
\end{tabular*}
\end{table}
\endgroup
\FloatBarrier

Panels (a) and (b) of Table~\ref{tab:verification-matrix} support the
bounds for A--E. With fixed targets and $\zeta=0.2$, the latest entry rises
from 6 to 18 calls for NLSF and from 5 to 14 for clipped ratio as coverage
goes from one call in B to three in C. Both settings have tracking radius
$\delta$ since $\omega=0$.

Panel (c) shows that in setting F both updates stay within their predicted
radii from call 50 through call 400, including all perturbations beginning at call 201.

\subsection{Optimization on synthetic problems}\label{sec:synthetic}
\subsubsection{Fixed quadratics}\label{sec:registered-main}
We compare gradient counts for different metrics and step sizes on
$f(x)=\tfrac12x^TAx-b^Tx$, with
\[
 A=\diag(a)+\gamma_c S_d,\qquad
 a_i=0.8\kappa^{(i-1)/(d-1)},\qquad
 b=Ax^{\rm t}.
\]
Here $x^{\rm t}$ is a prescribed solution. The matrix $S_d$ is symmetric with zero diagonal and unit Frobenius norm.
It is either banded with three off-diagonals on each side or dense with
symmetrized Gaussian entries. Combining the two structures with
$\gamma_c\in\{0.16,0.64\}$, $\kappa\in\{4,100\}$ and
$d\in\{12,50,200\}$ gives 24 matrices.
We retain the 14 matrices satisfying $r\le1/5$ and use three common
starting points per matrix.

The four update methods share an initial metric constructed by clipped ratio.
Starting from $I$, we reuse the pair $(s,As)$, $s=(1,-1,\ldots)^T$,
for the $N$ calls in Proposition~\ref{prop:coupled-calibration},
with $\delta=\beta(1/5)$, $\zeta=1/5$, $\kappa_{\log}=2$ and
$\eta=\max\{r/\zeta,0.1\}$.
Each method updates on its own optimization secants. NLSF uses
$\lambda_k=3/2$. Park and Yu apply the NLSF screening rule to their
own secant pairs and compute both the fits and the BB endpoints on the
selected coordinates. The fitting weights are $10^{-6}$ and the endpoint
scale is $1$.
A frozen clipped-ratio reference holds the shared initial metric fixed,
and an exact-diagonal reference uses $H=D^{-1}$.

We use the three step-size rules in Table~\ref{tab:step-size-rules}.
For identity scaling, the spectral step uses the extreme eigenvalues of $A$.
For the other metrics, it uses \eqref{eq:calibrated-spectral-bounds}
with $\bar\Delta=\beta(1/5)$. Runs with BB1 steps start with the corresponding
spectral step and then use $H_k$ and the preceding optimization secant pair
$(s_{k-1},y_{k-1})$.
For clipped ratio and NLSF, weighted Gershgorin bounds verify the
conditions for BB1 steps on all 14 matrices.
All methods stop when $\|\nabla f(x_k)\|_2\le10^{-10}$ or after 2000 iterations.
The gradient count includes the initial gradient, one acquisition
gradient for initialized metrics, and one gradient per optimization step.

On all 14 matrices, Proposition~\ref{prop:coupled-energy} gives a
worst-case energy-norm contraction factor of at most $43/107$ for clipped
ratio and NLSF with the spectral step, whereas the optimal fixed scalar step with
identity scaling has a factor of at least $3/5$.

\begin{table}[!ht]
\centering\small\setlength{\tabcolsep}{9pt}
\caption{Median gradient evaluations over 42 fixed-quadratic instances.
DIV denotes divergence on all 42 instances.}
\label{tab:absolute-counts}
\begin{tabular*}{\textwidth}{@{\extracolsep{\fill}}lrrr@{}}
\hline
 & \multicolumn{3}{c}{Choice of step size $\alpha_k$}\\
metric rule & Unit step & Spectral step & BB1 step\\
\hline
NLSF & $9$ & $12$ & $9$\\
clipped ratio & $9$ & $12$ & $9.5$\\
Park fit & $15$ & $17.5$ & $17.5$\\
Yu fit & $15$ & $17.5$ & $17.5$\\
identity ($I$) & $\mathrm{DIV}$ & $690$ & $77.5$\\
frozen clipped ratio & $10$ & $13$ & $9$\\
exact diagonal & $8$ & $11$ & $8$\\
\hline
\end{tabular*}
\end{table}
\FloatBarrier

In Table~\ref{tab:absolute-counts}, with BB1 steps, freezing the initial
metric reduces the median gradient count from $77.5$ with identity
scaling to $9$. Online NLSF and clipped ratio have medians of $9$ and $9.5$, so
initial calibration accounts for most of the savings. Both updates have
lower median gradient counts than the Park and Yu fits under all three
step-size rules.
Each configuration with a numerical count solves all 42 instances.

The conditioning sweep tests calibration savings when the solvers receive
$b$ and access to products $Av$, without structural bounds or a prescribed
sparsity pattern. We use both matrix constructions
with $\gamma_c=0.16$, $d\in\{50,500,2000\}$ and
$\kappa_2(D)\in\{4,10^2,\ldots,10^6\}$, with three starts per matrix.
One product in the same equal-magnitude direction gives $(s,y)$.
From $I$ we apply $N_{\rm obs}=\lceil\max_i|\log(s_i/y_i)|/2\rceil$
clipped-ratio calls to this pair. We hold the resulting metric fixed or update it by
clipped ratio or NLSF with $\eta=0.5$. Identity scaling uses zero
initialization products and exact diagonal scaling uses $d$ coordinate products.

All five methods start with $\alpha_0=1$ and use BB1 steps thereafter.
All runs reach $\|\nabla f(x_k)\|_2/\|\nabla f(x_0)\|_2\le10^{-10}$.
At each diagonal condition number,
the frozen metric and exact diagonal scaling require the same median
number of gradient evaluations during the solve. Including initialization
and the final residual check, the frozen metric uses fewer products than
both identity scaling and exact diagonal scaling on all 108 instances.
At $d=500$, the median totals are
$738$ products for identity scaling, $506$ for exact diagonal scaling and
$6.5$ for the frozen metric. Continuing with either online update after
calibration changes the total by at most one product per instance compared
with freezing the metric.

\subsubsection{Quadratic-plus-quartic problems}\label{sec:closedloop}
We compare the metrics using BB1 steps as the Hessian varies along the iterates. The
objective is $F(x)=f(x)+\lambda_g\|x\|_1$, where
\[
 f(x)=\tfrac12x^TAx-b^Tx+\tfrac14\sum_i\beta_i x_i^4.
\]
We use both matrix structures with $\gamma_c\in\{0.16,0.64\}$,
$\kappa\in\{4,10^2,10^3,10^4,10^5\}$ and
$d\in\{12,50,200\}$. Here $\kappa=\max_i a_i/\min_i a_i$ is the
quadratic part's diagonal scale ratio. The coefficients $\beta_i$ are
equally spaced from 0.02 to 0.08. We set
$b=Ax^{\rm t}+(\beta_i(x_i^{\rm t})^3)_i$ so that $x^{\rm t}$ minimizes $f$.
With $r<1$ on these matrices and $\eta=\min\{1,\max\{0.1,r/0.2\}\}$,
Proposition~\ref{prop:offline-family} bounds the relative errors of the
selected secant ratios by $r/\eta<1$.

At each scale, 12 matrices, three starts per matrix and
$\lambda_g\in\{0,0.1\}$ give 72 instances.
The four online methods start from $H_0=I$ and use the remaining update
parameters from Section~\ref{sec:registered-main}. For numerical stability,
each updated log-metric vector is projected onto a fixed box.
The initial-diagonal reference holds $h_i=1/\partial^2_{ii}f(x_0)$ fixed.
All methods use \eqref{eq:metric-proximal-iteration} with the untruncated
BB1 step in Table~\ref{tab:step-size-rules}, starting with
$\alpha_0=0.8/\lambda_{\max}(\nabla^2f(x_0))$, and stop when
\begin{equation}\label{eq:closedloop-stopping-residual}
 \bigl\|x-\prox_{\lambda_g\|\cdot\|_1}^{I}
 (x-\nabla f(x))\bigr\|_2<10^{-10}
\end{equation}
or after 1000 iterations. Gradient counts include the
initial evaluation and one evaluation at each new iterate.

\begin{table}[!htbp]
\centering\small\setlength{\tabcolsep}{5pt}
\caption{Quadratic-plus-quartic solves with BB1 steps.
Each entry gives the number reaching tolerance out of 72 (median gradient
evaluations among successful runs). A dash denotes no successful run.}
\label{tab:supp-closedloop-oracle}
\begin{tabular*}{\textwidth}{@{\extracolsep{\fill}}lccccc@{}}
\hline
Metric rule & $\kappa=4$ & $10^2$ & $10^3$ & $10^4$ & $10^5$\\
\hline
NLSF & 72 (25) & 72 (58) & 57 (49) & 51 (59) & 46 (77.5)\\
clipped ratio & 72 (25) & 72 (92) & 55 (43) & 47 (154) & 33 (61)\\
Park fit & 72 (30.5) & 59 (209) & 50 (286) & 39 (320) & 21 (403)\\
Yu fit & 72 (29) & 59 (209) & 50 (258) & 35 (319) & 21 (421)\\
identity ($I$) & 72 (32) & 72 (154) & 72 (511.5) & 0 (---) & 0 (---)\\
initial diagonal & 72 (13) & 72 (10) & 72 (9) & 72 (9) & 72 (9)\\
\hline
\end{tabular*}
\end{table}
\FloatBarrier

At the two lowest scales in Table~\ref{tab:supp-closedloop-oracle}, both
updates reduce the median gradient count relative to identity scaling.
At $\kappa=10^3$, identity scaling reaches tolerance on all 72 instances
with a median of 511.5 gradient evaluations, while NLSF and clipped ratio
reach tolerance on 57 and 55 instances with medians of 49 and 43,
respectively. At the two highest scales, they solve some cases while identity scaling
exhausts the budget on every case. At $\kappa=10^5$, the final residual
exceeds its initial value in 19 NLSF runs, 18 clipped-ratio runs and one
identity run. The fixed initial-diagonal reference reaches
tolerance in every case and has the lowest median gradient counts.

\subsection{Diagonal metrics from grouped secants on real data}\label{sec:real-data}
We use the UCI red-wine quality data with $n=1599$ samples, 11 physicochemical
input variables and recorded quality scores \cite{WineQuality2009}.
We solve $\min_x\|Xx-z\|_2^2/(2n)$ using centered, unscaled inputs $X$
and centered scores $z$, which eliminates the intercept
\cite{HastieTibshiraniFriedman2009}.

In a second test, we solve $Ax=b$ using three engineering matrices from
Matrix Market:
\texttt{bcsstm07}, \texttt{mhd416b} and \texttt{mhd3200b}
\cite{MatrixMarket}.
Each matrix is tested with three constructed right-hand sides:
an all-ones vector, an alternating-sign vector and a Gaussian vector
generated with a fixed seed.

For $A=X^TX/n$ in the wine problem and the supplied Hessians in the
engineering problems, greedy coloring \cite{WelshPowell1967} forms groups
$G_c$ with $A_{ij}=0$ for distinct $i,j\in G_c$.
Form $s_i^{(c)}=(-1)^i$ on $G_c$ and zero elsewhere, and compute
$y^{(c)}=As^{(c)}$.
Then $y_i^{(c)}=A_{ii}s_i^{(c)}$ on $G_c$, so $s_i^{(c)}/y_i^{(c)}$ gives
$1/A_{ii}$ on that group \cite{Bekas2007}.
For wine, each group contains one coordinate.

The grouped-secant Jacobi reference sets $h_i=s_i^{(c)}/y_i^{(c)}$ directly
for $i\in G_c$. From $H=I$, the four updates reuse these stored pairs
once per group per round with $\eta=0.5$. For each group $G_c$, the Park
and Yu components compute the fit and its BB projection endpoints from
$(s^{(c)}_{G_c},y^{(c)}_{G_c})$, using the same fitting weights and endpoint
scale as in Section~\ref{sec:registered-main}. Each method stops calibrating
when its maximum log-metric error is at most $0.1$ or it reaches the common
round limit.
For clipped ratio and NLSF, Theorem~\ref{thm:entrance} applies with
$\omega=0$ and $L$ equal to the number of groups.

With each metric held fixed, we solve $Ax=b$ from $x_0=0$ using the BB1 step
in Table~\ref{tab:step-size-rules} with $\alpha_0=1$.
We stop when $\|Ax-b\|_2/\|b\|_2\le10^{-8}$ or after $50{,}000$ iterations.
Here $b=X^Tz/n$ for the wine data.
We count all matrix--vector products $Av$ used for metric acquisition,
gradient updates and residual checks.

\begingroup
\setlength{\intextsep}{6pt plus 2pt minus 2pt}
\begin{table}[!htbp]
\centering\small\setlength{\tabcolsep}{5pt}
\caption{Total matrix--vector products on real-data problems.
Engineering counts are medians over three right-hand sides.
The grouped secant pairs cost 11, 13, 6 and 6 products, respectively.
CAP denotes budget exhaustion.}
\label{tab:real-data}
\begin{tabular*}{\textwidth}{@{\extracolsep{\fill}}lrrrr@{}}
\hline
metric rule & wine & \texttt{bcsstm07} & \texttt{mhd416b} & \texttt{mhd3200b}\\
\hline
NLSF & $85$ & $79$ & $125$ & $131$\\
clipped ratio & $84$ & $81$ & $108$ & $132$\\
Park fit & $84$ & $1132$ & $\mathrm{CAP}$ & $\mathrm{CAP}$\\
Yu fit & $84$ & $1133$ & $\mathrm{CAP}$ & $\mathrm{CAP}$\\
identity ($I$) & $\mathrm{CAP}$ & $1153$ & $\mathrm{CAP}$ & $\mathrm{CAP}$\\
grouped-secant Jacobi & $84$ & $81$ & $108$ & $132$\\
\hline
\end{tabular*}
\end{table}
\FloatBarrier

Clipped ratio and NLSF reach the calibration tolerance on all four
Hessians and the solve tolerance for every right-hand side. As shown in
Table~\ref{tab:real-data}, clipped ratio and grouped-secant Jacobi have
identical reported product counts on all four problems. On
\texttt{bcsstm07}, the median total cost drops
from 1,153 products with identity scaling to 81 with grouped-secant Jacobi
and 79 with NLSF. On \texttt{mhd416b}, NLSF uses 125 products and Jacobi uses 108.

For wine, the two BB endpoints of each singleton group coincide
with the exact inverse diagonal entry, so the Park and Yu fits recover the
target in one round. Each engineering matrix contains a group with a diagonal
ratio above 3,500. By Proposition~\ref{prop:parkyu-fail}, the maximum
log-metric error after projection exceeds $0.69$ for both fits. Hence
neither can attain the calibration tolerance of $0.1$. Both fits reach
the solve tolerance on \texttt{bcsstm07}.
\endgroup

\section{Discussion and conclusion}\label{sec:conclusion}
This paper establishes finite-entry and tracking guarantees for
diagonal metric updates based on secant observations.
Under coordinate coverage and sufficiently slow target variation, a
uniform coordinatewise error decrease yields explicit bounds. With reliable
secant ratios on the selected coordinates, clipped ratio and NLSF satisfy
this decrease condition. Amplitude dependence and BB projection can
obstruct it for the Park and Yu fits.
When some selected observations are unreliable, bounds on their one-step
error increases still give entry and tracking guarantees. These require
reliable corrections to outweigh the combined error increases and target
variation by a uniform margin in each block.

On fixed coupled quadratics, screened updates preserve the calibrated
accuracy, yielding explicit contraction factors for the objective gap.
We also obtain local contraction on quadratic-plus-quartic problems.
For quadratics with a known relative row-coupling bound below one, we
characterize the minimax estimation error from one secant pair and the
optimal one-step energy-norm contraction for a prescribed equal-magnitude
direction.

The controlled experiments illustrate the entry and tracking bounds.
On fixed quadratics, initial calibration accounts for most of the
reduction in gradient evaluations. With varying curvature, the updates reduce median gradient
counts at the two lowest scales. At the highest scale, some runs reach
tolerance and others end with residuals above their initial values. On
real-data problems, clipped ratio and grouped-secant Jacobi have
identical reported product counts.

Several limitations and directions for future work remain.
Verifying the contraction conditions may require additional information about
$A$ when structural bounds are unavailable. On nonlinear problems, one
open question is whether several recent secant pairs can verify coordinate
coverage and bound both observation error and target drift at low cost.
With mini-batch gradients, such checks
must also account for sampling error. Strong coupling can leave substantial
ill-conditioning even after exact diagonal scaling. A further question is
which off-diagonal entries the same pairs can estimate well enough to
improve the search direction and justify the cost of a block proximal step.

\section*{Statements and Declarations}
\paragraph{Funding}
This work was partially funded by the National Natural Science Foundation of China under Grant No.~12288201.

\paragraph{Competing interests}
The authors declare no competing interests.

\paragraph{Author contributions}
X.~Li developed the theory, implemented the method,
designed and executed the experiments, and wrote the manuscript.  Y.~Yuan
supervised the work, contributed to formulating the metric-error
framework and its scope, and revised the manuscript.  Both authors
read and approved the final manuscript.

\paragraph{Ethics approval and consent to participate}
Not applicable.  No participants were recruited and no animals were involved.
The controlled and synthetic experiments use generated instances.
The real-data applications use public UCI regression data and Matrix Market
engineering matrices.

\paragraph{Consent for publication}
Not applicable.

\paragraph{Data Availability Statement}
The wine data and engineering matrices are publicly available from the
UCI repository and Matrix Market \cite{WineQuality2009,MatrixMarket}.
The authors maintain the experimental code and reproduction instructions.

\paragraph{Disclosure on AI Use}
ChatGPT and Codex (OpenAI) assisted with mathematical derivations, proof
checking, code development, and numerical verification.
The authors assume responsibility for all content.

\bibliography{sdm_references}

\end{document}